\documentclass[11pt]{amsart}
\usepackage{amssymb}
\usepackage{amsthm}
\usepackage{mathrsfs}
\usepackage{stmaryrd}
\usepackage{enumitem}
\usepackage[french,english]{babel}
\usepackage[utf8]{inputenc}
\usepackage[T1]{fontenc}
\usepackage{lmodern}
\usepackage[all]{xy}
\usepackage[colorlinks=true]{hyperref}
\hypersetup{colorlinks, citecolor=blue, filecolor=black, linkcolor=black, urlcolor=black}
\usepackage{upref}
\usepackage{array}
\usepackage{color}
\usepackage{tikz-cd}
\usepackage{verbatim}
\usepackage{framed}
\usepackage[capitalize]{cleveref}
\usepackage{mathdots}
\usepackage{dsfont}

\makeatletter\def\SL@eqnlefttext #1{\hbox to 0pt{\kern 60pt 
		\llap{\SL@margintext{#1}\quad}\hss}}
\makeatother

\DeclareMathOperator{\Ker}{Ker}

\DeclareMathOperator{\Hom}{Hom}

\DeclareMathOperator{\End}{End}

\DeclareMathOperator{\Tr}{Tr}

\newtheorem{theorem}{Theorem}[section]
\newtheorem{prop}[theorem]{Proposition}
\newtheorem{lemma}[theorem]{Lemma}

\theoremstyle{definition}
\newtheorem{rem}[theorem]{Remark}
\newtheorem{definition}[theorem]{Definition}

\newtheorem{con}[theorem]{Construction}
\newtheorem{nota}[theorem]{Notation}

\numberwithin{equation}{section}
\numberwithin{equation}{theorem}

\newcommand{\quash}[1]{}

\title{Local monodromy of Kloosterman sheaves, $L$-functions and orthogonal simple wild parameters}
\author{Yezheng Gao }
\date{}

\begin{document}
	\selectlanguage{english}
	
	\maketitle
	
	\begin{abstract}
		Let $p$ be an odd prime number and $n$ be a positive integer with $p\mid n$. In this paper, we compute the local monodromy image at $\infty$ of the Kloosterman sheaf $\mathrm{Kl}_n$ over $\mathbb{G}_{\mathrm{m},\bar{\mathbb{F}}_p}$ by constructing an explicit representation. We then apply this construction in calculation of degree formulas of $L$-functions associated to $\mathrm{Sym}^k\mathrm{Kl}_n$ and $\wedge^k\mathrm{Kl}_n$. As another application, we classify orthogonal simple wild parameters and compute the Swan conductors of spin representations.
	\end{abstract}
	
	\section{Introduction}
	
	\subsection{Kloosterman sheaves and local monodromy representations}
	Let $p$ be an odd prime number and $\mathbb{F}_q$ be a finite extension of $\mathbb{F}_p$. For a prime number $\ell\neq p$, fix a nontrivial additive character $\psi:\mathbb{F}_p\rightarrow\bar{\mathbb{Q}}_\ell^\times$ and set $\Psi_q=\psi\circ\Tr_{\mathbb{F}_q/\mathbb{F}_p}$. The Kloosterman sum in $n$ variables over $\mathbb{F}_q$ is defined by
	\[\mathrm{Kl}_n(a,\mathbb{F}_q)=\sum_{x_1,\cdots,x_n\in\mathbb{F}_q^\times,~\prod_{i=1}^{n}x_i=a}\Psi_q(x_1+\cdots+x_n),\quad a\in \mathbb{F}_q^\times.\]
	
	In \cite{De77}, Deligne constructed a rank $n$ lisse $\ell$-adic sheaf $\mathrm{Kl}_n$ on $\mathbb{G}_{\mathrm{m},\mathbb{F}_q}$, called the Kloosterman sheaf, which is a geometric realization of the Kloosterman sum. Katz then developed the theory of generalized Kloosterman sheaves $\mathrm{Kl}(\Psi_q;\chi_1,\cdots,\chi_n)$ for multiplicative characters $\chi_i:\mathbb{F}_q^\times\rightarrow\bar{\mathbb{Q}}_\ell^\times$ in \cite{Ka88}. Moreover, the Kloosterman local systems were generalized to reductive groups in \cite{H-N-Y13}.
	
	Restricting $\mathrm{Kl}_n$ to $\infty$, we obtain a representation $\rho_{\mathrm{Kl}_n,\infty}$ of the inertia subgroup $I=\mathrm{Gal}(F^\mathrm{sep}/F)$, where $F=\bar{\mathbb{F}}_p((x))$. When $n,p$ are coprime, Fu-Wan determined the image of $\rho_{\mathrm{Kl}_n,\infty}$ in \cite{F-W05}. In this case, the image of the wild inertia subgroup $P\subseteq I$ is an abelian group of exponent $p$. In \cite{Gao27}, the author showed a parallel result via the $p$-adic method. When $n=q>1$ is a power of $p$, we have the following description of the image of $\rho_{\mathrm{Kl}_n,\infty}$.
	
	\begin{prop} [Proposition \ref{main of Galois} and \ref{image of generalized Kl_q}] \label{1.1}
		Let $q>1$ be a power of $p$ and $G$ be the image of $\rho_{\mathrm{Kl}_q,\infty}$. Then $G$ is isomorphic to a semidirect product $H\rtimes\mathbb{Z}/(q+1)\mathbb{Z}$, where the wild image $H$ is the noncommutative Heisenberg group of order $pq^2$. The lower number ramification filtration of $G$ is given by
		\[G_0=G,\quad G_1\simeq H,\quad G_2=\cdots=G_{q+1}\simeq\mathbb{F}_p,\quad G_{q+2}=\{1\}.\]
	\end{prop}
	
	\begin{rem}
		Proposition \ref{1.1} can be deduced from Katz-Tiep's local monodromy results in \cite{Ka18,K-T21}. In this paper, we give a new proof as follows. The key point is that any representation $\chi:I\rightarrow\mathrm{SL}_q$ with finite image and pure of break $\frac{1}{q}$ is isomorphic to $\rho_{\mathrm{Kl}_q,\infty}$ up to multiplicative translation by \cite[Theorem 8.6.3]{Ka90}. We then conclude the proof by constructing an explicit representation
		\begin{equation} \label{pure of break 1/q}
			\chi:I\rightarrow\mathrm{SL}_q,\quad\chi(I)\simeq H\rtimes\mathbb{Z}/(q+1)\mathbb{Z},\quad\chi~\mathrm{is~pure~of~break}~\frac{1}{q}.
		\end{equation}
		Our construction of $\chi$ is based on explicit matrix realizations. In \cite{I-T23}, Imai-Tsushima gave another construction of a representation satisfying \eqref{pure of break 1/q} via \'etale cohomology theory.
	\end{rem}
	
	When $n=dq$ where $d,p$ are coprime, we describe $\rho_{\mathrm{Kl}_n,\infty}$ as an induced representation in Proposition \ref{general Kl_n}.
	
	\subsection{Degree formulas of $L$-functions}
	Let $\mathcal{F}$ be either a symmetric power or a wedge power of $\mathrm{Kl}_n$. As an application of our construction in \eqref{pure of break 1/q}, we compute the degree of the $L$-function associated to $\mathcal{F}$, which equals to the Swan conductor of $\mathcal{F}$ at $\infty$ by Grothendieck-Ogg-Shafarevich formula \cite{SGA5}. Once the image of $\rho_{\mathrm{Kl}_n,\infty}$ is known, we can use its ramification filtration to compute $\mathrm{Swan}_\infty(\mathcal{F})$ and obtain the degree formula of $L$-functions.
	
	When $n,p$ are coprime, the degree formula for $\mathrm{Sym}^k\mathrm{Kl}_n$ is computed by Fu-Wan in \cite{F-W05}. Mieda calculated the explicit $L$-function associated to $\wedge^2\mathrm{Kl}_n$ for arbitrary $n$ in \cite{Mi21}. In this paper, we establish the degree formulas for $\mathrm{Sym}^k\mathrm{Kl}_n$ and $\wedge^k\mathrm{Kl}_n$ in the case where $p\mid n$.
	
	\begin{theorem} [Theorem \ref{degree formula q}]
		Let $q>1$ be a power of p. For any positive integer $k$ we have
		\[\mathrm{deg}~L(\mathbb{G}_\mathrm{m},\mathrm{Sym}^k\mathrm{Kl}_q,T)=\begin{cases}
			\frac{1}{q}\binom{k+q-1}{k}, & p\nmid k \\
			\frac{q-1}{q^2}\Big(\binom{k+q-1}{k}-\binom{k/p+q/p-1}{k/p}\Big), & p\mid k
		\end{cases}\]
		\[\mathrm{deg}~L(\mathbb{G}_\mathrm{m},\wedge^k\mathrm{Kl}_q,T)=\begin{cases}
			\frac{1}{q}\binom{q}{k}, & p\nmid k \\
			\frac{q-1}{q^2}\Big(\binom{q}{k}-\binom{q/p}{k/p}\Big), & p\mid k
		\end{cases}\]
	\end{theorem}
	
	For general $n=dq$ with $p\nmid d$, the degree formulas are given in Theorem \ref{degree formula}.
	
	An interesting phenomenon is that when $k=2$, we have the following degree formulas uniformly in $n$.
	\[\mathrm{deg}~L(\mathbb{G}_\mathrm{m},\mathrm{Sym}^2\mathrm{Kl}_n,T)=\Big\lfloor\frac{n+1}{2}\Big\rfloor,\quad\mathrm{deg}~L(\mathbb{G}_\mathrm{m},\wedge^2\mathrm{Kl}_n,T)=\Big\lfloor\frac{n-1}{2}\Big\rfloor,\quad\forall~n\geq1.\]
	
	\subsection{Orthogonal simple wild parameters}
	We now apply our results to the study of orthogonal simple wild parameters. Let $\check{G}$ be a connected semisimple group over $\bar{\mathbb{Q}}_\ell$ with Lie algebra $\check{\mathfrak{g}}$. Following Gross-Reeder's definition in \cite{G-R10}, a homomorphism $\phi:I\rightarrow\check{G}(\bar{\mathbb{Q}}_\ell)$ with finite image is called a \textit{simple wild parameter} if
	\[\check{\mathfrak{g}}^{I}=0,\quad\mathrm{Swan}(\check{\mathfrak{g}})=\mathrm{rank}(\check{G}),\]
	where $I$ acts on $\check{\mathfrak{g}}$ through the composition of $\phi$ with the adjoint representation. For example, $\rho_{\mathrm{Kl}_n,\infty}$ is a simple wild parameter of $\mathrm{SL}_n$.
	
	By \cite{X-Z22}, we can construct simple wild parameters of $\mathrm{SO}_N$ using $\rho_{\mathrm{Kl}_{2r},\infty}$ where $r=\Big\lfloor\frac{N-1}{2}\Big\rfloor$. In this paper, we conversely show that any simple wild parameter of $\mathrm{SO}_N$ originates from $\rho_{\mathrm{Kl}_{2r},\infty}$ in the classification theorem as follows.
	\begin{theorem} [Theorem \ref{classification}] \label{classification in introduction}
		Assume that $N\geq7$.
		
		(1) A continuous homomorphism $\phi:I\to\mathrm{SO}_N$ with finite image is a simple wild parameter if and only if there exists an irreducible orthogonal representation $\tau$ of $I$, such that
		\[\mathrm{Std}\circ\phi\simeq
		\begin{cases}
			\tau\oplus\varepsilon,&N=2r+1\\
			\tau\oplus\varepsilon\oplus\mathds{1},&N=2r+2
		\end{cases}\]
		where $\mathrm{Std}$ is the standard representation, $\varepsilon$ is the unique nontrivial quadratic character of $I$, and
		\[\dim\tau=2r,\quad\det\tau=\varepsilon,\quad
		\mathrm{Swan}(\tau)=1.\]
		
		(2) Choose a tame character $\omega:I\rightarrow\bar{\mathbb{Q}}_\ell^\times$ satisfying $\omega^{2r}=\varepsilon$. Then $\tau\otimes\omega$ is isomorphic to a multiplicative translation of $\rho_{\mathrm{Kl}_{2r},\infty}$.
	\end{theorem}
	
	As an application of Theorem \ref{classification in introduction}, we now consider simple wild parameters of the spin group $\mathrm{Spin}_N$ and compute the Swan conductors of spin representations. The formulas in the case $p\nmid r$ behave differently from those in the case $p\mid r$.

	\begin{theorem} [Proposition \ref{(p,r)=1} and Theorem \ref{application theorem}] \label{spin}
		Let $\phi:I\rightarrow\mathrm{Spin}_N$ be a simple wild parameter. Let $\sigma$ be the spin representation if $N=2r+1$, and be one of the half spin representations if $N=2r+2$.
		
		(1) When $p\nmid r$, Let $\zeta_{2r}\in\bar{\mathbb{F}}_p$ be a primitive $2r^\mathrm{th}$ root of unity. Define
		\[f(p,r)=\#\Big\{(\epsilon_0,\cdots,\epsilon_{r-1})\in\{\pm1\}^r~\Big|~\sum_{i=0}^{r-1}\epsilon_i\zeta_{2r}^i=0\Big\}.\]
		Then we have
		\[\mathrm{Swan}(\sigma\circ\phi)=\frac{2^r-f(p,r)}{2r}.\]
		
		(2) When $r=q>1$ is a power of $p$, we have
		\[\mathrm{Swan}(\sigma\circ\phi)=\frac{q2^q-(q-1)2^{q/p}-\sum_{p\mid j}\binom{q}{j}}{2q^2}.\]
	\end{theorem}
	
	When $r=Dq$ where $D,p$ are coprime, $\mathrm{Swan}(\sigma\circ\phi)$ is also calculated in Theorem \ref{application theorem}.
	
	\begin{rem}
		The difference between the formulas in Theorem \ref{spin} is attributed to the general theory as follows. Let $\check{G}$ be a connected semisimple group with Coxeter number $h$. When $p>h$, Gross-Reeder showed in \cite{G-R10} that for any simple wild parameter $\phi$ of $\check{G}$, the wild image $\phi(P)$ lies in a maximal torus of $\check{G}$, and $\phi(I)$ admits a unique positive upper ramification break $\frac{1}{h}$. The computation of Swan conductors is then relatively simple. This result is partly extended to the case $p\nmid h$ by Xu-Yi in \cite{X-Y26}. However, when $p\mid h$, the wild image $\phi(P)$ is not necessarily contained in a maximal torus, and the ramification filtration of $\phi(I)$ is more complicated.
	\end{rem}
	
	\subsection{Organization of the paper}
	In Section \ref{Construction of pure break representation}, we construct a $q$-dimensional representation $\chi:I\rightarrow\mathrm{SL}_q$ with finite image and pure of break $\frac{1}{q}$. In Section \ref{Local monodromy image of Kloosterman sheaves}, we compute the local monodromy image at $\infty$ of generalized Kloosterman sheaves via $\chi$. In Section \ref{L-functions of symmetric powers and wedge products}, we apply the construction of $\chi$ again to calculate the degree formulas of $L$-functions associated to $\mathrm{Sym}^k\mathrm{Kl}_n$ and $\wedge^k\mathrm{Kl}_n$. In Section \ref{Applications to orthogonal simple wild parameters}, we first classify orthogonal simple wild parameters, and then we apply the classification results to compute the Swan conductors of spin representations.
	
	\subsection*{Acknowledgements}
	This article is a part of the author's thesis prepared at Academy of Mathematics and Systems Science. The author would like to express great gratitude to his thesis advisor Daxin Xu for leading
	him to this question and for patient guidance.
	
	The author is supported by National Key R\&D Program of China (Grant No. 2025YFA1018000).
	
	\subsection*{AI disclosure}
	ChatGPT-6.2 Astra was used to find the local monodromy results by Katz-Tiep in \cite{Ka18,K-T21} and the construction by Imai-Tsushima in \cite{I-T23}, to explore a proof of Proposition \ref{Swan=1}, and to check the proofs throughout the manuscript. The paper is human-written and the author takes full responsibility for the correctness of the results.
	
	\section{Construction of pure break representation} \label{Construction of pure break representation}
	Let $p$ be an odd prime number and $q>1$ be a power of $p$. Let $F=\bar{\mathbb{F}}_p((x))$ and $I=\mathrm{Gal}(F^\mathrm{sep}/F)$. The main result of this section is Theorem \ref{final consturction}, in which we construct a representation $\chi:I\rightarrow\mathrm{SL}_q$ with finite image and pure of break $\frac{1}{q}$ in the sense of Katz in \cite[Definition 1.2]{Ka88}.
	
	\subsection{Heisenberg groups and representations}
	
	Let $(V,<,>)$ be a $2$-dimensional $\mathbb{F}_q$-vector space equipped with an alternating form $<,>$ defined by
	\[<v,w>=\mathrm{Tr}_{\mathbb{F}_q/\mathbb{F}_p}(v_1w_2-v_2w_1),\quad v=(v_1,v_2)^\mathrm{T},w=(w_1,w_2)^\mathrm{T}.\]
	
	\begin{definition} \label{extraspecial}
		Define a $p$-group $H$ of order $pq^2$ by
		\[H=\{(v,z)|v\in V,z\in\mathbb{F}_p\}\]
		with the group law
		\[(v,z)\cdot(v',z')=(v+v',z+z'+<v,v'>).\]
	\end{definition}
	
	\begin{rem}
		The group $H$ is exactly the Heisenberg group of order $pq^2$. It is generated by the center $(0,\mathbb{F}_p)$ and elements of the form $h_v=(v,0)$ with the following relationship
		\begin{equation} \label{structure of H}
			h_vh_{v'}=(0,<v,v'>)h_{v+v'}.
		\end{equation}
	\end{rem}
	
	\begin{nota}
		Let $\ell$ be a prime number not necessarily different from $p$. Fix a nontrivial additive character
		\[\psi:\mathbb{F}_p\rightarrow \bar{\mathbb{Q}}_\ell^\times,\]
		and define
		\[\Psi=\psi\circ\mathrm{Tr}_{\mathbb{F}_q/\mathbb{F}_p}.\]
		Let $\mathcal{H}$ be the $\bar{\mathbb{Q}}_\ell$-vector space of functions from $\mathbb{F}_q$ to $\bar{\mathbb{Q}}_\ell$.
	\end{nota}
	
	\begin{definition}
		Given $u\in\mathbb{F}_q$, define $S_u,W_u\in\mathrm{GL}(\mathcal{H})$ as follows.
		\begin{equation} \label{translation}
			S_uf(x)=f(x+u),~W_uf(x)=\Psi(ux)f(x),\quad \forall~f\in\mathcal{H}.
		\end{equation}
	\end{definition}
	
	\begin{lemma} \label{rep of H and eigenvalues}
		(1) The map
		\begin{equation} \label{rep of H}
			\phi:H\rightarrow\mathrm{GL}(\mathcal{H}),~\Big(v=(v_1,v_2)^\mathrm{T},z\Big)\mapsto\psi(\frac{z+\mathrm{Tr}_{\mathbb{F}_q/\mathbb{F}_p}(v_1v_2)}{2})W_{v_2}S_{v_1}
		\end{equation}
		is a faithful representation of $H$ into $\mathrm{SL}(\mathcal{H})$.
		
		(2) If $h\in H$ is not in the center $(0,\mathbb{F}_p)$, then the eigenvalues of $h$ through $\phi$ are $p^\mathrm{th}$ roots of unity $1,\zeta_p,\cdots,\zeta_p^{p-1}\in\bar{\mathbb{Q}}_\ell$, each with multiplicity $\frac{q}{p}$.
	\end{lemma}
	\begin{proof}
		First note that
		\begin{equation} \label{S-W}
			\Psi(ij)W_iS_j=S_jW_i,\quad\forall~i,j\in\mathbb{F}_q.
		\end{equation}
		
		For any $h=\Big((v_1,v_2)^\mathrm{T},z\Big),h'=\Big((v_1^\prime,v_2^\prime)^\mathrm{T},z'\Big)\in H$, we compute from \eqref{S-W} that
		\[\begin{split}
			\phi(h)\phi(h')=\psi(\frac{\mathrm{Tr}_{\mathbb{F}_q/\mathbb{F}_p}(v_1v_2+v_1^\prime v_2^\prime)+z+z'}{2})\Psi(v_1v_2^\prime)W_{v_2}W_{v_2^\prime}S_{v_1}S_{v_1^\prime} \\
			=\psi(\frac{\mathrm{Tr}_{\mathbb{F}_q/\mathbb{F}_p}(v_1v_2+v_1^\prime v_2^\prime)+z+z'}{2})\Psi(v_1v_2^\prime)W_{v_2+v_2^\prime}S_{v_1+v_1^\prime}.
		\end{split}\]
		\[\begin{split}
			\phi(hh')=\phi\Big((v_1+v_1^\prime,v_2+v_2^\prime)^\mathrm{T},z+z'+\mathrm{Tr}_{\mathbb{F}_q/\mathbb{F}_p}(v_1v_2^\prime-v_1^\prime v_2)\Big) \\
			=\psi(\frac{\mathrm{Tr}_{\mathbb{F}_q/\mathbb{F}_p}(v_1v_2+v_1^\prime v_2^\prime)+z+z'}{2})\Psi(v_1v_2^\prime)W_{v_2+v_2^\prime}S_{v_1+v_1^\prime}.
		\end{split}\]
		Hence $\phi(hh')=\phi(h)\phi(h')$ and $\phi$ is a representation of $H$.
		
		For $i\in\mathbb{F}_q$, define $\delta_i\in\mathcal{H}$ by
		\begin{equation} \label{delta basis}
			\delta_i(x)=\begin{cases}
				1, & x=i \\
				0, & x\neq i.
			\end{cases}
		\end{equation}
		They form a $\bar{\mathbb{Q}}_\ell$-basis of $\mathcal{H}$.
		
		Let $h=\Big((v_1,v_2)^\mathrm{T},z\Big)\in H$. If $v_1=v_2=0$ then $\phi(h)$ is scalar multiplication by $\psi(\frac{z}{2})$, whose determinant is $\psi(\frac{z}{2})^q=1$, hence $\phi(h)\in\mathrm{SL}(\mathcal{H})$.
		
		Now suppose that $h$ is not in the center. If $v_1=0$, then $v_2\neq0$ and $\phi(h)$ maps $\delta_i$ to $\psi(\frac{z}{2})\Psi(v_2i)\delta_i$, therefore $\phi(h)$ is diagonal with eigenvalues $\Psi(v_2i),i\in\mathbb{F}_q$. Since $v_2\neq0$, we conclude that the eigenvalues of $\phi(h)$ are $1,\zeta_p,\cdots,\zeta_p^{p-1}\in\bar{\mathbb{Q}}_\ell$, each with multiplicity $\frac{q}{p}$, and that $\mathrm{det}(\phi(h))=1$. If $v_1\neq0$, then the matrix of $\phi(h)$ is block diagonal, with each $p\times p$ block equal to
		\begin{equation} \label{matrix of h}
			\psi(\frac{z+\mathrm{Tr}_{\mathbb{F}_q/\mathbb{F}_p}(v_1v_2)}{2})\begin{pmatrix}
				& & & \Psi(v_2i) \\
				\Psi\Big(v_2(i-v_1)\Big) & & & \\
				& \ddots & & \\
				& & \Psi\Big(v_2(i-(p-1)v_1)\Big)
			\end{pmatrix}
		\end{equation}
		for some $i\in\mathbb{F}_q$. Since the characteristic polynomial of the block \eqref{matrix of h} is $X^p-1$, we conclude that $\mathrm{det}(\phi(h))=1$, and the eigenvalues of $\phi(h)$ are $1,\zeta_p,\cdots,\zeta_p^{p-1}\in\bar{\mathbb{Q}}_\ell$, each with multiplicity $\frac{q}{p}$.
		
		From the discussion above, we obtain that $\phi$ is a faithful representation of $H$ into $\mathrm{SL}(\mathcal{H})$, and (2) holds.
	\end{proof}
	
	The group $\mathrm{SL}_2(\mathbb{F}_q)$, which preserves the alternating form $<~,~>$, acts on $H$ by
	\begin{equation} \label{action of g}
		\mathrm{SL}_2(\mathbb{F}_q)\times H\rightarrow H,~\Big(g,h=(v,z)\Big)\mapsto(gv,z).
	\end{equation}
	
	\begin{lemma} \label{action of sympletic}
		Let $g\in\mathrm{SL}_2(\mathbb{F}_q)$.
		
		(1) The map sending $h\in H$ to $gh$ is an automorphism of $H$.
		
		(2) There exists an element $U_g\in\mathrm{GL}(\mathcal{H})$, such that
		\begin{equation} \label{pro rep}
			U_g\phi(h)U_g^{-1}=\phi(gh),\quad\forall~h\in H.
		\end{equation}
	\end{lemma}
	
	\begin{proof}
		(1) is trivial since $g$ preserves the alternating form $<,>$.
		
		To prove (2), it suffices to show that \eqref{pro rep} holds for generators
		\[g_c=\begin{pmatrix}
			1 & 0 \\
			c & 1
		\end{pmatrix},~g'=\begin{pmatrix}
			0 & -1 \\
			1 & 0
		\end{pmatrix},\quad c\in\mathbb{F}_q.\]
		Define $U_{g_c},U_{g'}\in\mathrm{GL}(\mathcal{H})$ by
		\begin{equation} \label{U_g}
			U_{g_c}f(x)=\Psi(-\frac{cx^2}{2})f(x),~U_{g'}f(x)=\sum_{y\in\mathbb{F}_q}\Psi(-xy)f(y),\quad\forall~f\in\mathcal{H}.
		\end{equation} 
		The inverses of $U_{g_c},U_{g'}$ are given by
		\begin{equation} \label{U_g^-1}
			U_{g_c}^{-1}f(x)=\Psi(\frac{cx^2}{2})f(x),~U_{g'}^{-1}f(x)=\frac{1}{q}\sum_{y\in\mathbb{F}_q}\Psi(xy)f(y),\quad\forall~f\in\mathcal{H}.
		\end{equation}
		
		Combining \eqref{translation}, \eqref{rep of H}, \eqref{action of g}, \eqref{U_g} and \eqref{U_g^-1} together, for any $h=\Big((v_1,v_2)^\mathrm{T},z\Big)\in H$ we have
		\[U_{g_c}\phi(h)U_{g_c}^{-1}f(x)=\psi(\frac{z+\mathrm{Tr}_{\mathbb{F}_q/\mathbb{F}_p}(cv_1^2+v_1v_2)}{2})\Psi(cv_1x+v_2x)f(x+v_1)=\phi(g_ch)f(x),\quad\forall~f\in\mathcal{H},\]
		\[U_{g'}\phi(h)U_{g'}^{-1}f(x)=\psi(\frac{z-\mathrm{Tr}_{\mathbb{F}_q/\mathbb{F}_p}(v_1v_2)}{2})\Psi(v_1x)f(x-v_2)=\phi(g'h)f(x),\quad\forall~f\in\mathcal{H}.\]
		Hence \eqref{pro rep} holds for $g_c,g'$, and we have finished the proof.
	\end{proof}
	
	\subsection{Galois extension and ramification filtration}
	Fix a primitive $(q+1)^\mathrm{th}$ root of unity $\zeta\in\mathbb{F}_{q^2}$. Equip $F=\bar{\mathbb{F}}_p((x))$ with a discrete valuation
	\[v_F:F\rightarrow\mathbb{Z},\quad x\mapsto1.\]
	
	\begin{con} \label{Galois extension}
		First consider a tamely ramified extension $N=\bar{\mathbb{F}}_p((t))/F$, where $t^{q+1}=x$.
		Then consider the Artin-Schreier extension $M=N(\alpha)/N$, where $\alpha$ satisfies the following equation
		\[\alpha^{q^2}-\alpha=t^{-1}.\]
		Finally consider the Artin-Schreier extension $L=M(\beta)/M$, where $\beta$ satisfies the following equation
		\[\beta^p-\beta=(\zeta-\zeta^q)\alpha^qt^{-1}.\]
		We obtain a tower of extensions $L/M/N/F$.
	\end{con}
	
	\begin{prop} \label{main of Galois}
		(1) The extension $L/F$ is Galois and totally ramified of degree $pq^2(q+1)$.
		
		(2) Let $G=\mathrm{Gal}(L/F)$, then the lower number ramification filtration of $G$ is given by
		\begin{equation} \label{ram of G}
			G_0=G,\quad G_1\simeq H,\quad G_2=\cdots=G_{q+1}\simeq\mathbb{F}_p,\quad G_{q+2}=\{1\},
		\end{equation}
		where $H$ is the Heisenberg group of order $pq^2$ in Definition \ref{extraspecial}.
	\end{prop}
	
	To prove Proposition \ref{main of Galois}, we need the following lemmas.
	
	\begin{lemma} \label{lemma A-S}
		Let $q'>1$ be a power of $p$. Let $(E,v)$ be a discrete valuation field containing $\mathbb{F}_{q'}$, where $v(\mathbb{F}_{q'})=0$. Choose a uniformizer $\omega\in E$ and fix a positive integer $m$ coprime to $p$. Consider the Artin-Schreier extension $E(x)/E$, where $x$ satisfies
		\[x^{q'}-x=e,\quad e\in E, v(e)=-mv(\omega).\]
		
		(1) The extension $E(x)/E$ is Galois and totally ramified of degree $q'$. 
		
		(2) Let $A$ be the Galois group of $E(x)/E$, then the lower number ramification filtration of $A$ is given by
		\begin{equation} \label{A-S fil}
			A_0=\cdots=A_m=A\simeq\mathbb{F}_{q'},\quad A_{m+1}=\{1\}.
		\end{equation}
	\end{lemma}
	\begin{proof}
		We first prove (1).
		
		According to Artin-Schreier theory, $E(x)/E$ is a Galois extension, and the Galois group $A$ is either trivial or isomorphic to $\mathbb{F}_{q'}$.
		
		The discrete valuation $v$ naturally extends to $E(x)$. We may assume that $v$ is normalized so that $v(\omega)=1$. We then have $v(x)=-\frac{m}{q'}$. Since $m$ is coprime to $p$, we can find positive integers $n,r$ such that $q'r-mn=1$. We compute that
		\[v(x^n\omega^r)=-\frac{mn}{q'}+r=\frac{1}{q'}.\]
		Hence $v\Big(E(x)\Big)=\frac{1}{q'}\mathbb{Z}$ and $E(x)/E$ is totally ramified of degree $q'$. The Galois group $A$ is then isomorphic to $\mathbb{F}_{q'}$.
		
		Next, we show (2).
		
		Note that $\eta=x^n\omega^r$ is a uniformizer of $E(x)$. Any nontrivial $\sigma\in A$ is of the form
		\[\sigma(x)=x+i,~i\in\mathbb{F}_{q'}^\times.\]
		We compute that
		\[\sigma(\eta)-\eta=\Big((x+i)^n-x^n\Big)\omega^r=\omega^r\sum_{k=0}^{n-1}\binom{n}{k}x^ki^{n-k}.\]
		Clearly we have
		\[v(\sigma(\eta)-\eta)=v(ni\omega^rx^{n-1})=r-\frac{m(n-1)}{q'}=\frac{m+1}{q'}=(m+1)v(\eta).\]
		This exactly shows \eqref{A-S fil} by definition of the lower number ramification filtration.
	\end{proof}
	
	\begin{lemma} \label{L/N}
		The extension $L/N$ is Galois and totally ramified of degree $pq^2$.
	\end{lemma}
	\begin{proof}
		Equip $N=\bar{\mathbb{F}}_p((t))$ with a discrete valuation
		\[v_N:N\rightarrow\mathbb{Z},\quad t\mapsto1.\]
		
		According to Lemma \ref{lemma A-S} (1), the extension $M/N$ is Galois and totally ramified of degree $q^2$. Write
		\begin{equation} \label{beta to gamma}
			\beta=\gamma+\Big((\zeta^q-\zeta)\alpha^{q+1}\Big)^\frac{q}{p}+\Big((\zeta^q-\zeta)\alpha^{q+1}\Big)^\frac{q}{p^2}+\cdots+(\zeta^q-\zeta)\alpha^{q+1},
		\end{equation}
		then $L=M(\gamma)$ and $\gamma$ satisfies the following equation
		\begin{equation} \label{gamma}
			\gamma^p-\gamma=2(\zeta^q-\zeta)\alpha^{q+1}.
		\end{equation}
		
		Denote the extension of $v_N$ to $M$ by $v_M$. We have
		\begin{equation} \label{v(alpha)}
			v_M(\alpha^{q+1})=-(q+1)v_M(\alpha^{-1}).
		\end{equation} 
		
		Since $\alpha^{-1}$ is a uniformizer of $M$, we conclude that $L/M$ is Galois and totally ramified of degree $p$ by \eqref{gamma}, \eqref{v(alpha)} and Lemma \ref{lemma A-S} (1).
		
		Now $L/N$ is totally ramified of degree $pq^2$. To show that $L/N$ is Galois, it suffices to show that each element of $\mathrm{Gal}(M/N)$ can be extended to an $N$-automorphism of $L$.
		
		Any $\sigma\in\mathrm{Gal}(M/N)$ is of the form
		\[\sigma(\alpha)=\alpha+u,\quad u\in \mathbb{F}_{q^2}.\]
		We can extend $\sigma$ to $L$ by setting
		\begin{equation} \label{ext of sigma}
			\sigma(\beta)=\beta+\Big(u^q(\zeta-\zeta^q)\alpha\Big)^\frac{q^2}{p}+\Big(u^q(\zeta-\zeta^q)\alpha\Big)^\frac{q^2}{p^2}+\cdots+u^q(\zeta-\zeta^q)\alpha.
		\end{equation}
		We check that
		\[\sigma(\beta)^p-\sigma(\beta)=\beta^p-\beta+u^q(\zeta-\zeta^q)(\alpha^{q^2}-\alpha)=(\zeta-\zeta^q)\Big(\sigma(\alpha)\Big)^qt^{-1},\]
		hence \eqref{ext of sigma} really extends $\sigma$ to $L/N$.
	\end{proof}
	
	\begin{lemma} \label{structure of P}
		Let $P$ (resp. $J$) be the Galois group of $L/N$ (resp. $L/M$). 
		
		(1) The lower number ramification filtration of $P$ is given by
		\begin{equation} \label{ram of P}
			P_0=P_1=P,\quad P_2=\cdots=P_{q+1}=J\simeq\mathbb{F}_p,\quad P_{q+2}=\{1\}.
		\end{equation}
		
		(2) The Galois group $P$ is isomorphic to the Heisenberg group $H$ in Definition \ref{extraspecial}.
	\end{lemma}
	\begin{proof}
		We first prove (1).
		
		According to \eqref{A-S fil}, the lower number ramification filtration of $\mathrm{Gal}(M/N)=P/J$ is given by
		\begin{equation} \label{quotient}
			(P/J)_0=(P/J)_1=P/J,\quad (P/J)_{2}=\{1\}.
		\end{equation}
		Applying Herbrand's theorem and Herbrand's function, we conclude from \eqref{quotient} that
		\begin{equation} \label{upper}
			P_0=P_1=P,\quad P_i\subseteq J,~i\geq2.
		\end{equation}
		By \eqref{A-S fil}, \eqref{gamma} and \eqref{v(alpha)}, the lower number ramification filtration of $J$ is given by
		\begin{equation} \label{subgroup}
			J_0=J_1=\cdots=J_{q+1}=J,\quad J_{q+2}=\{1\}.
		\end{equation}
		We conclude the proof by \eqref{upper}, \eqref{subgroup} and the fact that $J_i=P_i\cap J$.
		
		Next, we show (2).
		
		Note that $P$ is generated by its center $J$ and elements $\sigma_u$ of the form
		\[\sigma_u(\alpha)=\alpha+u,\quad u\in\mathbb{F}_{q^2},\]
		\[\sigma_u(\beta)=\beta+\Big(u^q(\zeta-\zeta^q)\alpha\Big)^\frac{q^2}{p}+\Big(u^q(\zeta-\zeta^q)\alpha\Big)^\frac{q^2}{p^2}+\cdots+u^q(\zeta-\zeta^q)\alpha.\]
		Denote the elements of $J$ by $\tau_c$ such that
		\[\tau_c(\alpha)=\alpha,\quad\tau_c(\beta)=\beta+c,~c\in\mathbb{F}_p.\]
		Since $1,\zeta$ is an $\mathbb{F}_q$ basis of $\mathbb{F}_{q^2}$, there exist unique $a_u,b_u\in\mathbb{F}_q$, such that
		\begin{equation} \label{a_u b_u}
			u(\zeta-\zeta^q)=a_u+b_u\zeta.
		\end{equation}
		
		Now define a map
		\begin{equation} \label{isomorphic to H}
			\Phi: P\rightarrow H,\quad\sigma_u\mapsto\Big((a_u,b_u)^\mathrm{T},0\Big),\quad\tau_c\mapsto\Big((0,0)^\mathrm{T},c\Big).
		\end{equation}
		To show that $\Phi$ is an isomorphism, it suffices to check that $\Phi$ preserves the generating relationship \eqref{structure of H}, i.e.
		\begin{equation} \label{generating relationship}
			\sigma_u\sigma_v=\tau_c\sigma_{u+v},\quad c=\Tr_{\mathbb{F}_q/\mathbb{F}_p}(a_ub_v-a_vb_u).
		\end{equation}
		
		We compute that
		\[\sigma_u\sigma_v(\alpha)=\alpha+u+v=\tau_c\sigma_{u+v}(\alpha),\]
		\[\sigma_u\sigma_v(\beta)=\beta+c+\Big((u+v)^q(\zeta-\zeta^q)\alpha\Big)^\frac{q^2}{p}+\cdots+(u+v)^q(\zeta-\zeta^q)\alpha=\tau_c\sigma_{u+v}(\beta).\]
		Therefore \eqref{generating relationship} holds and $\Phi$ is an isomorphism.
	\end{proof}
	
	\begin{proof} [Proof of Theorem \ref{main of Galois}]
		We first prove (1).
		
		The extension $N/F$ is clearly Galois and totally ramified of degree $q+1$. Since $L/N$ is Galois and totally ramified of degree $pq^2$ by Lemma \ref{L/N}, it suffices to show that each element of $\mathrm{Gal}(N/F)$ can be extended to an $F$-automorphism of $L$.
		
		Choose a generator $\lambda:t\mapsto\zeta t$ of $\mathrm{Gal}(N/F)$, we can extend $\lambda$ to $L/F$ by setting
		\begin{equation} \label{ext of lambda}
			\lambda(t)=\zeta t,\quad\lambda(\alpha)=\zeta^{-1}\alpha,\quad\lambda(\beta)=\beta.
		\end{equation}
		
		Next, we show (2).
		
		Note that $P=\mathrm{Gal}(L/N)$ is the Sylow $p$-subgroup of $G$, hence $G_1=P\simeq H$. We then conclude the proof by \eqref{ram of P} and the fact that $P_i=G_i\cap P$. 
	\end{proof}
	
	\subsection{Final construction}
	In this section, we fix the basis $\delta_i$ of $\mathcal{H}$ in \eqref{delta basis}. Now the composition of $\phi$ in \eqref{rep of H} and $\Phi$ in \eqref{isomorphic to H} gives an injective homomorphism of $P$ into $\mathrm{SL}_q$. Our goal is to extend $\phi\circ\Phi$ to an injective homomorphism of $G$ into $\mathrm{SL}_q$.
	
	\begin{con} \label{normalization of U_g}
		Let $\nu=\zeta+\zeta^{-1}$, then $\nu\in\mathbb{F}_q$ since $\nu^q=\nu$. Let
		\[g=\begin{pmatrix}
			0 & -1 \\
			1 & \nu
		\end{pmatrix}\in\mathrm{SL}_2(\mathbb{F}_q),\]
		then by Lemma \ref{action of sympletic}, there exists $U_g\in\mathrm{GL}_q$ such that
		\begin{equation} \label{action of}
			U_g\phi(h)U_g^{-1}=\phi(gh),\quad\forall~h\in H.
		\end{equation}
		Since the order of $g$ in $\mathrm{SL}_2(\mathbb{F}_q)$ is $q+1$, we deduce from \eqref{action of} that
		\[U_g^{q+1}\phi(h)U_g^{-(q+1)}=\phi(g^{q+1}h)=\phi(h),\quad\forall~h\in H.\]
		Hence $U_g^{q+1}$ is forced to be a scalar matrix, say $U_g^{q+1}=cI_q$ for some $c\in \bar{\mathbb{Q}}_\ell^\times$. Choose an element $d\in\bar{\mathbb{Q}}_\ell$ satisfying $d^{q+1}=c^{-1}$ and write $e=\mathrm{det}(dU_g)$. Define
		\[U=edU_g.\]
		Now $U_g$ is normalized to $U\in\mathrm{SL}_q$, and the order of $U$ in $\mathrm{SL}_q$ is $q+1$.
	\end{con}
	
	\begin{theorem} \label{final consturction}
		(1) Define a map $\theta:G\mapsto\mathrm{SL}_q$ by
		\[\theta|_P=\phi\circ\Phi,\quad\theta(\lambda)=U,\]
		where $\lambda$ is in \eqref{ext of lambda} and $U$ is in Construction \ref{normalization of U_g}. Then $\theta$ is an injective homomorphism.
		
		(2) Let $\pi:I\rightarrow G$ be the natural restriction map, then the representation $\chi=\theta\circ\pi:I\rightarrow\mathrm{SL}_q$ is pure of break $\frac{1}{q}$ in the sense of Katz in \cite[Definition 1.2]{Ka88}.
	\end{theorem}
	\begin{proof}
		We first prove (1).
		
		Note that $G$ is generated by $P$ and $\lambda$ with the generating relationship
		\begin{equation} \label{structute of G}
			\lambda\sigma_u\lambda^{-1}=\sigma_{\zeta u},\quad\lambda\tau_c\lambda^{-1}=\tau_c,\quad u\in\mathbb{F}_{q^2},~c\in\mathbb{F}_p,
		\end{equation}
		where $\sigma_u,\tau_c$ are defined in Lemma \ref{structure of P}. Since $\theta|_P$ is already an injective homomorphism and the order of $U$ in $\mathrm{SL}_q$ is $q+1$, it suffices to show that $\theta$ preserves the relationship \eqref{structute of G}, i.e.
		\begin{equation} \label{theta preserves}
			\theta(\lambda)\theta(\sigma_u)\theta(\lambda)^{-1}=\theta(\sigma_{\zeta u}),\quad\theta(\lambda)\theta(\tau_c)\theta(\lambda)^{-1}=\theta(\tau_c).
		\end{equation}
		
		According to \eqref{action of g}, \eqref{pro rep} and \eqref{isomorphic to H}, we have
		\begin{equation} \label{left of theta preserves}
			\theta(\lambda)\theta(\sigma_u)\theta(\lambda)^{-1}=U_g\phi\Big((a_u,b_u)^\mathrm{T},0\Big)U_g^{-1}=\phi\Big(g(a_u,b_u)^\mathrm{T},0\Big)=\phi\Big((-b_u,a_u+\nu b_u)^\mathrm{T},0\Big).
		\end{equation} 
		Meanwhile, by \eqref{a_u b_u} we find that
		\[\zeta u(\zeta-\zeta^q)=a_u\zeta+b_u\zeta^2=-b_u+(a_u+\nu b_u)\zeta.\]
		Hence we have
		\begin{equation} \label{right of theta preserves}
			\theta(\sigma_{\zeta u})=\phi\Big((a_{\zeta u},b_{\zeta u})^\mathrm{T},0\Big)=\phi\Big((-b_u,a_u+\nu b_u)^\mathrm{T},0\Big).
		\end{equation}
		We then conclude by \eqref{left of theta preserves} and \eqref{right of theta preserves} that
		\[\theta(\lambda)\theta(\sigma_u)\theta(\lambda)^{-1}=\theta(\sigma_{\zeta u}).\]
		Finally, since $\theta(\tau_c)$ is a scalar matrix by \eqref{rep of H}, it clearly commutes with $U=\theta(\lambda)$, and \eqref{theta preserves} is proved.
		
		Next, we show (2).
		
		The vector space $\mathcal{H}$ of functions from $\mathbb{F}_q$ to $\bar{\mathbb{Q}}_\ell$ is the module on which $I$ acts.
		
		From \eqref{ram of G} we find that $\frac{1}{q}$ is the largest upper number ramification break of $G$, and the action of $G^\frac{1}{q}$ is scalar multiplication by $p^\mathrm{th}$ roots of unity. We then have
		\[\mathcal{H}^{I^\frac{1}{q}}=\mathcal{H}^{G^\frac{1}{q}}=0,\]
		hence there is no break of $\chi$ strictly smaller than $\frac{1}{q}$. Moreover, there is no break of $\chi$ strictly larger than $\frac{1}{q}$ since $G^r=1$ whenever $r>\frac{1}{q}$.
		
		We conclude that $\chi$ is pure of break $\frac{1}{q}$. 
	\end{proof}
	
	\section{Local monodromy image of Kloosterman sheaves} \label{Local monodromy image of Kloosterman sheaves}
	
	The main results of this section are Proposition \ref{image of generalized Kl_q} in which we recover Katz-Tiep's result of image of $\rho_{\mathrm{Kl}_q,\infty}$ using the explicit $\chi$ constructed in Section \ref{Construction of pure break representation}, and Proposition \ref{general Kl_n} in which we describe the structure of $\rho_{\mathrm{Kl}_n,\infty}$ for general $n$ with $p\mid n$.
	
	\subsection{Kloosterman sheaves and Kummer sheaves}
	\begin{definition}
		Let $p$ be an odd prime number and $\ell\neq p$ be another prime number. Fix a nontrivial additive character $\psi$ from $\mathbb{F}_p$ to $\bar{\mathbb{Q}}^\times_\ell$. Let $q>1$ be a power of $p$, then we obtain a character
		\[\Psi_q:~\mathbb{F}_q\rightarrow\bar{\mathbb{Q}}^\times_\ell,\quad\Psi_q=\psi\circ\mathrm{Tr}_{\mathbb{F}_q/\mathbb{F}_p}.\]
		
		(1) Let $n$ be a positive integer and $\chi_1,\cdots,\chi_n$ be not necessarily distinct multiplicative characters from $\mathbb{F}_q^\times$ to $\bar{\mathbb{Q}}^\times_\ell$. In \cite[Theorem 4.1.1]{Ka88}, Katz defined a rank $n$ lisse $\ell$-adic sheaf
		\[\mathcal{H}=\mathrm{Kl}(\Psi_q;\chi_1,\cdots,\chi_n)\]
		on $\mathbb{G}_{\mathrm{m},\mathbb{F}_q}$, called the \textit{generalized Kloosterman sheaf}. When each $\chi_i$ is trivial, $\mathcal{H}$ coincides with Deligne's $\mathrm{Kl}_n$. We view $\mathcal{H}$ as a sheaf on $\mathbb{G}_{\mathrm{m},\bar{\mathbb{F}}_p}$ via base change to $\bar{\mathbb{F}}_p$ throughout this section.
		
		(2) Let
		\[\rho_\mathcal{H}:~\pi_1(\mathbb{G}_{\mathrm{m},\bar{\mathbb{F}}_p},\eta)\rightarrow\mathrm{GL}(\mathcal{H}_\eta)\]
		be the associated \textit{global monodromy representation} of $\mathcal{H}$, where $\eta$ is a geometric generic point of $\mathbb{G}_{\mathrm{m},\bar{\mathbb{F}}_p}$. Restricting $\rho_\mathcal{H}$ to $\infty$, we obtain the \textit{local monodromy representation}
		\[\rho_{\mathcal{H},\infty}:~I\rightarrow\mathrm{GL}(\mathcal{H}_\eta),\]
		where $I=\mathrm{Gal}(F^\mathrm{sep}/F)$ and $F=\bar{\mathbb{F}}_p((x))$. Let $P$ be the wild inertia subgroup of $I$.
	\end{definition}
	
	\begin{rem} \label{independence of q}
		Let $\mathbb{F}_{q'}/\mathbb{F}_q$ be a finite extension and $\chi_1,\cdots,\chi_n$ be multiplicative characters from $\mathbb{F}_q^\times$ to $\bar{\mathbb{Q}}^\times_\ell$. Let $\mathrm{N}_{\mathbb{F}_{q'}/\mathbb{F}_q}$ be the norm map and
		\[\chi'_i=\chi_i\circ\mathrm{N}_{\mathbb{F}_{q'}/\mathbb{F}_q},\quad i=1,\cdots,n.\]
		Let $\mathcal{H}$ (resp. $\mathcal{H}'$) denote the Kloosterman sheaf associated to $\chi_1,\cdots,\chi_n$ (resp. $\chi'_1,\cdots,\chi'_n$) on $\mathbb{G}_{\mathrm{m},\mathbb{F}_q}$ (resp. $\mathbb{G}_{\mathrm{m},\mathbb{F}_{q'}}$). Then we have
		\[\mathcal{H}'\simeq\mathcal{H}\otimes_{\mathbb{F}_q}\mathbb{F}_{q'}.\]
		Therefore $\mathcal{H}$ coincides with $\mathcal{H}'$ after base change to $\bar{\mathbb{F}}_p$.
		
		For the reasons above, we do not mind which finite field $\chi_i$ is defined on. However, the order of $\chi_i$ is a useful invariant, i.e.
		\[\mathrm{ord}(\chi_i)=\mathrm{ord}(\chi'_i),\quad\forall~\mathbb{F}_{q'}/\mathbb{F}_q.\]
	\end{rem}
	
	\begin{definition}
		(1) Let $d$ be a positive integer coprime with $p$. Define the \textit{Kummer cover}
		\begin{equation} \label{Kummer cover}
			[d]:~\mathbb{G}_{\mathrm{m},y}\rightarrow\mathbb{G}_{\mathrm{m},x},\quad x\mapsto y^d.
		\end{equation}
		
		(2) Let $q>1$ be a power of $p$ and $\lambda$ be a multiplicative character from $\mathbb{F}_q^\times$ to $\bar{\mathbb{Q}}_\ell^\times$ of order $N$. Let $\mu_N$ be the group of $N^\mathrm{th}$ roots of unity in $\mathbb{F}_q^\times$. Then $\lambda$ induces a character
		\[\lambda':~\mu_N\rightarrow\bar{\mathbb{Q}}_\ell^\times,\quad\lambda(t)=\lambda'(t^\frac{q-1}{N}),\quad\forall~t\in\mathbb{F}_q^\times.\]
		The Kummer cover $[N]$ in \eqref{Kummer cover} induces a surjection
		\[\phi_N:~\pi_1(\mathbb{G}_{\mathrm{m},\bar{\mathbb{F}}_p},\eta)\rightarrow\mu_N,\]
		where $\eta$ is a geometric generic point. We then obtain a one-dimensional representation
		\[\lambda'\circ\phi_N:~\pi_1(\mathbb{G}_{\mathrm{m},\bar{\mathbb{F}}_p},\eta)\rightarrow\bar{\mathbb{Q}}_\ell^\times.\]
		The rank one lisse $\ell$-adic sheaf $\mathcal{L}_\lambda$ associated to this representation is called the \textit{Kummer sheaf} associated to $\lambda$. It is tamely ramified at $0$ and $\infty$, and the local monodromy representation at $\infty$ is given by
		\begin{equation} \label{Kummer local monodromy}
			\rho_{\mathcal{L}_\lambda,\infty}=\lambda'\circ\phi_N\Big|_{I}.
		\end{equation}
	\end{definition}
	
	\subsection{Rank $q$ case}
	
	\begin{nota} \label{generalized Kl_q}
		Let $q>1$ be a power of $p$. Let $\chi_1,\cdots,\chi_q$ be not necessarily distinct multiplicative characters of a finite extension of $\mathbb{F}_p$. According to Remark \ref{independence of q}, we may assume that $\chi_1,\cdots,\chi_q$ are defined over a common finite extension of $\mathbb{F}_p$. Let
		\[\Delta=\prod_{i=1}^{q}\chi_i,\quad b=\mathrm{ord}(\Delta).\]
	\end{nota}
	
	We need Katz's Local Rigidity Theorem as follows.
	\begin{theorem} \label{local rigidity}
		\cite[Theorem 8.6.3]{Ka90} Let $V,W$ be finite-dimensional $\bar{\mathbb{Q}}_\ell$-representations of $I$ such that the image of $I$ is finite. Suppose that
		\[\dim V=\dim W=s,\quad\det V\simeq\det W,\]
		and $V,W$ are both pure of break $\frac{1}{s}$. Then there exists a unique $c\in\bar{\mathbb{F}}_p^\times$ such that $V$ is isomorphic to the multiplicative translation of $W$ induced by $x\mapsto cx$.
	\end{theorem}
	
	\begin{prop} \label{image of generalized Kl_q}
		Let $\mathcal{H}$ be the generalized Kloosterman sheaf associated to $\chi_1,\cdots,\chi_q$ in Notation \ref{generalized Kl_q}. Let $Q$ (resp. $J$) be the image of $P$ (resp. $I$) under $\rho_{\mathcal{H},\infty}$. Then $Q$ is isomorphic to the Heisenberg group $H$ of order $pq^2$ in Definition \ref{extraspecial}, and $J$ is isomorphic to a semidirect product $Q\rtimes\mathbb{Z}/m\mathbb{Z}$, where
		\[m=\mathrm{lcm}(q+1,b).\]
	\end{prop}
	\begin{proof}
		Let
		\[\mathcal{H}_0=\mathrm{Kl}(\Psi_q;1,\cdots,1).\] 
		
		The determinant sheaves are computed as follows using \cite[Corollary 7.4.1.3]{Ka88}.
		\[\mathrm{det}(\mathcal{H})\simeq\mathcal{L}_\Delta,\quad\mathrm{det}(\mathcal{H}_0)\simeq\mathcal{L}_\mathds{1}.\]
		Note that we omit the twist with a geometrically constant sheaf since we are working on $\bar{\mathbb{F}}_p$.
		
		By \cite[Theorem 4.1.1 (3)]{Ka88}, $\rho_{\mathcal{H},\infty}$ and $\rho_{\mathcal{H}_0,\infty}$ are pure of break $\frac{1}{q}$. Recall that in Theorem \ref{final consturction}, we have constructed a representation $\chi:I\rightarrow\mathrm{SL}_q$ with finite image and pure of break $\frac{1}{q}$. Then by Theorem \ref{local rigidity}, $\rho_{\mathcal{H}_0,\infty}$ is isomorphic to a multiplicative translation of $\chi$. Since multiplication translation stabilizes the image of monodromy representations, we conclude by Proposition \ref{main of Galois} that Proposition \ref{image of generalized Kl_q} is true for this specific $\mathcal{H}_0$.
		
		Since the order of $\Delta$ is coprime with $p$, we can pick a character $\delta$ such that $\delta^q=\Delta$. We compute that
		\[\mathrm{det}(\mathcal{H}_0\otimes\mathcal{L}_\delta)\simeq\mathcal{L}_\mathds{1}\otimes\mathcal{L}_\Delta\simeq\mathcal{L}_\Delta\simeq\mathrm{det}(\mathcal{H}).\]
		Then by Theorem \ref{local rigidity} again, we have
		\[J=\rho_{\mathcal{H},\infty}(I)\simeq\rho_{\mathcal{H}_0\otimes\mathcal{L}_\delta,\infty}(I).\]
		Since $\mathcal{L}_\delta$ is tamely ramified at $\infty$, we find that
		\[Q=\rho_{\mathcal{H},\infty}(P)\simeq\rho_{\mathcal{H}_0\otimes\mathcal{L}_\delta,\infty}(P)=\rho_{\mathcal{H}_0,\infty}(P)\simeq H.\]
		
		Let $\tau\in I$ such that the image $\bar{\tau}\in I/P$ is a topological generator, i.e. any finite quotient of $I/P$ is generated by the image of $\bar{\tau}$. Write
		\[s=\rho_{\mathcal{H}_0,\infty}(\tau),\quad t=\rho_{\mathcal{L}_\delta,\infty}(\tau)\in\bar{\mathbb{Q}}_\ell^\times,\]
		then $ts$ is a generator of the tame quotient of $\rho_{\mathcal{H}_0\otimes\mathcal{L}_\delta,\infty}(I)$.
		
		By the result of $\mathcal{H}_0$, $q+1$ is the smallest positive integer $a$ such that $s^a\in Q$. By \eqref{Kummer local monodromy}, $t$ is a primitive $b^\mathrm{th}$ root of unity where $b=\mathrm{ord}(\Delta)$ is coprime with $p$. Hence $m=\mathrm{lcm}(q+1,b)$ is the smallest positive integer $a$ such that $(ts)^a\in Q$, i.e. the order of $ts$ in the tame quotient of $\rho_{\mathcal{H}_0\otimes\mathcal{L}_\delta,\infty}(I)$ is $m$.
		
		We conclude that
		\[Q\simeq H,\quad J\simeq\rho_{\mathcal{H}_0\otimes\mathcal{L}_\delta,\infty}(I)\simeq Q\rtimes\mathbb{Z}/m\mathbb{Z}.\]
	\end{proof}
	
	\subsection{General case}
	\begin{nota}
		Let $n=dq$ where $q>1$ is a power of $p$ and $p\nmid d$. Let $\xi_1,\cdots,\xi_n$ be multiplicative characters of a finite extension of $\mathbb{F}_p$. Recall the Kummer cover $[d]:~\mathbb{G}_{\mathrm{m},y}\rightarrow\mathbb{G}_{\mathrm{m},x}$ in \eqref{Kummer cover}, which induces an exact sequence at $\infty$
		\[1\rightarrow I_y\rightarrow I_x\rightarrow\mathbb{Z}/d\mathbb{Z}\rightarrow1.\]
		Since the Kummer cover does not change the wild inertia subgroup, we do not distinguish between $P_x,P_y$ and will denote them by $P$.
	\end{nota}
	
	\begin{prop} \label{general Kl_n}
		Let $\mathcal{E}$ be the generalized Kloosterman sheaf on $\mathbb{G}_{\mathrm{m},x}$ associated to $\xi_1,\cdots,\xi_n$.
		
		(1) There exists a $q$-dimensional representation $\lambda$ of $I_y$ pure of break $\frac{1}{q}$, and $\lambda\Big|_{P}$ is absolutely irreducible, such that
		\begin{equation} \label{induced representation}
			\rho_{\mathcal{E},\infty}\simeq\mathrm{Ind}_{I_y}^{I_x}\lambda.
		\end{equation}
		Moreover, there exist multiplicative characters $\chi_1,\cdots,\chi_q$ of a finite extension of $\mathbb{F}_p$ and the associated generalized Kloosterman sheaf $\mathcal{N}$ on $\mathbb{G}_{\mathrm{m},y}$, such that $\lambda$ is isomorphic to a multiplicative translation of $\rho_{\mathcal{N},\infty}$.
		
		(2) When $\prod_{i=1}^{n}\xi_i$ is trivial,
		\[\rho_{\mathcal{E},\infty}:~I_x\rightarrow\mathrm{SL}_n\]
		is a simple wild parameter.
	\end{prop}
	\begin{proof}
		We first prove (1).
		
		Since $\rho_{\mathcal{E},\infty}$ is of rank $n$ and pure of break $\frac{1}{n}$ by \cite[Theorem 4.1.1 (3)]{Ka88}, the existence of $\lambda$ and the induced representation in \eqref{induced representation} is guaranteed by \cite[Proposition 1.14]{Ka88}.
		
		According to \cite[Corollary 1.5.7]{Ka86}, there exists a lisse $\ell$-adic sheaf $\mathcal{V}$ on $\mathbb{G}_{\mathrm{m},y}$ called the canonical extension of $\lambda$, such that $\mathcal{V}$ is tamely ramified at $0$ and
		\begin{equation} \label{canonical extension}
			\rho_{\mathcal{V},\infty}\simeq\lambda.
		\end{equation}
		Then $\mathcal{V}$ is totally wildly ramified at $\infty$ and
		\[\mathrm{Swan}_\infty(\mathcal{V})=\mathrm{Swan}(\lambda)=1.\]
		Note that $\mathcal{E}$ can be defined over a finite extension of $\mathbb{F}_p$, hence $\mathcal{V}$ can also be defined over a (possibly larger) finite extension of $\mathbb{F}_p$. Then $\rho_{\mathcal{V},0}$ is automatically quasi-unipotent.
		
		By \cite[Theorem 8.7.1]{Ka88}, there exist multiplicative characters $\chi_1,\cdots,\chi_q$ of a finite extension of $\mathbb{F}_p$ and the associated generalized Kloosterman sheaf $\mathcal{N}$ on $\mathbb{G}_{\mathrm{m},y}$, together with a geometrically constant rank one lisse sheaf $\mathcal{T}$, such that $\mathcal{V}\otimes\mathcal{T}$ is isomorphic to a multiplicative translation of $\mathcal{N}$. Since we are working on $\bar{\mathbb{F}}_p$, the geometrically constant sheaf $\mathcal{T}$ is trivial. We then conclude by \eqref{canonical extension} that $\lambda$ is isomorphic to a multiplicative translation of $\rho_{\mathcal{N},\infty}$.
		
		Next, we show (2).
		
		Since $\prod_{i=1}^{n}\xi_i$ is trivial, we have
		\[\mathrm{det}(\mathcal{E})\simeq\mathcal{L}_{\prod_{i=1}^{n}\xi_i}\simeq\bar{\mathbb{Q}}_\ell,\]
		hence $\rho_{\mathcal{E},\infty}$ takes value in $\mathrm{SL}_n$.
		
		Let $\mathrm{Ad}(\mathcal{E})$ (resp. $\mathrm{End}(\mathcal{E})$) be the adjoint sheaf (resp. endomorphism sheaf) of $\mathcal{E}$, then we have a decomposition
		\begin{equation} \label{decomposition of End}
			\mathrm{End}(\mathcal{E})\simeq\mathrm{Ad}(\mathcal{E})\bigoplus\bar{\mathbb{Q}}_\ell.
		\end{equation}
		To show that $\rho_{\mathcal{E},\infty}$ is a simple wild parameter, we need to check by definition that
		\begin{equation} \label{simple wild parameter}
			\mathfrak{sl}_n^{I_x}=0,\quad \mathrm{Swan}_\infty(\mathrm{Ad}(\mathcal{E}))=n-1.
		\end{equation}
		
		According to \cite[Proposition 1.14]{Ka88}, there exist $d$ pairwise nonisomorphic absolutely irreducible $q$-dimensional representations $\omega_1,\cdots,\omega_d$ of $P$, such that
		\[\rho_{\mathcal{E},\infty}\Big|_{P}\simeq\bigoplus_{i=1}^{d}\omega_i.\]
		Moreover, let $\tau\in I_x$ such that the image of $\tau$ in $I_x/P$ is a topological generator, then after relabeling the indices, the action of $\tau$ is given by
		\begin{equation} \label{cyclic permutation}
			\tau(\omega_i)=\omega_{i+1},\quad i=1,\cdots,d-1,\quad\tau(\omega_d)=\omega_1.
		\end{equation}
		
		By absolutely irreducibility of $\omega_i$ and Schur's lemma, we have
		\[\mathrm{End}(\rho_{\mathcal{E},\infty})^{P}=\mathrm{End}_{P}(\rho_{\mathcal{E},\infty})\simeq\bigoplus_{i=1}^{d}\bar{\mathbb{Q}}_\ell\pi_i,\]
		where $\pi_i$ is the projection of $\rho_{\mathcal{E},\infty}$ onto $\omega_i$. We then deduce from the action of $\tau$ in \eqref{cyclic permutation} that
		\begin{equation} \label{trivial fixed space}
			\mathrm{End}(\rho_{\mathcal{E},\infty})^{I_x}=\Big(\bigoplus_{i=1}^{d}\bar{\mathbb{Q}}_\ell\pi_i\Big)^\tau=\bar{\mathbb{Q}}_\ell\sum_{i=1}^{d}\pi_i\simeq\bar{\mathbb{Q}}_\ell\mathrm{id},\quad\mathfrak{sl}_n^{I_x}=\mathrm{End}(\rho_{\mathcal{E},\infty})^{I_x}\cap\mathfrak{sl}_n=0.
		\end{equation}
		
		To compute the Swan conductor, let
		\[\mathcal{E}^\vee\simeq\mathrm{Kl}(\psi^{-1};\xi_1^{-1},\cdots,\xi_n^{-1})\otimes\bar{\mathbb{Q}}_\ell(1)^{\otimes(n-1)}\]
		be the dual sheaf of $\mathcal{E}$. Since
		\[\psi^{-1}(x)=\psi(-x),\quad\forall~x\in\mathbb{F}_p,\]
		we compute by \cite[Proposition 10.4.1]{Ka88} that
		\[\mathrm{Swan}_\infty(\mathrm{Kl}(\psi^{-1};\xi_1^{-1},\cdots,\xi_n^{-1})\otimes\mathrm{Kl}(\psi;\xi_1,\cdots,\xi_n))=n-1.\]
		Therefore we have
		\[\mathrm{Swan}_\infty(\mathrm{End}(\mathcal{E}))=\mathrm{Swan}_\infty(\mathcal{E}^\vee\otimes\mathcal{E})=\mathrm{Swan}_\infty(\mathrm{Kl}(\psi^{-1};\xi_1^{-1},\cdots,\xi_n^{-1})\otimes\mathrm{Kl}(\psi;\xi_1,\cdots,\xi_n))=n-1.\]
		Note that $\mathrm{Swan}_\infty(\bar{\mathbb{Q}}_\ell)=0$, we then conclude by \eqref{decomposition of End} that
		\begin{equation} \label{Swan conductor}
			\mathrm{Swan}_\infty(\mathrm{Ad}(\mathcal{E}))=\mathrm{Swan}_\infty(\mathrm{End}(\mathcal{E}))=n-1.
		\end{equation}
		
		Combining \eqref{trivial fixed space} and \eqref{Swan conductor} together, we have shown \eqref{simple wild parameter} and finished the proof.
	\end{proof}
	
	\begin{rem}
		When $\prod_{i=1}^{n}\xi_i$ is trivial, choose $\tau\in I$ such that the image $\bar{\tau}\in I_x/P$ is a topological generator, then $\tau^d$ generates $I_y/P$. We deduce from \eqref{induced representation} that
		\begin{equation} \label{det relation of induced rep}
			\mathrm{det}\Big(\rho_{\mathcal{E},\infty}(\tau)\Big)=(-1)^{q(d-1)}\mathrm{det}\Big(\lambda(\tau^d)\Big)=1.
		\end{equation}
		
		Since $\lambda$ is isomorphic to a multiplicative translation of $\rho_{\mathcal{N},\infty}$ in Proposition \ref{general Kl_n}, we find that $\mathrm{det}(\lambda)$ is geometrically isomorphic to
		\[\mathrm{det}(\rho_{\mathcal{N},\infty})\simeq\mathcal{L}_\Delta,\]
		where $\Delta=\prod_{i=1}^{q}\chi_i$.
		
		We conclude by \eqref{det relation of induced rep} that $\Delta$ is trivial when $d$ is odd, and is a nontrivial quadratic character when $d$ is even. In both cases, the image of $\rho_{\mathcal{N},\infty}$ is isomorphic to $H\rtimes\mathbb{Z}/(q+1)\mathbb{Z}$ since the order of $\Delta$ divides $q+1$ in Proposition \ref{image of generalized Kl_q}.
	\end{rem}
	
	\section{$L$-functions of symmetric powers and wedge products} \label{L-functions of symmetric powers and wedge products}
	
	Let $E$ be a finite extension of $\mathbb F_p$. Let $\ell\neq p$ be a prime number. Fix a nontrivial additive character $\psi$ from $\mathbb{F}_p$ to $\bar{\mathbb{Q}}^\times_\ell$ and define
	\[\Psi_E:~E\rightarrow\bar{\mathbb{Q}}^\times_\ell,\quad\Psi_E=\psi\circ\mathrm{Tr}_{E/\mathbb{F}_p}.\] Let $n$ be a positive integer and
	\[\mathrm{Kl}_n=\mathrm{Kl}(\Psi_E;1,\ldots,1)\]
	be the rank $n$ Kloosterman sheaf on $\mathbb{G}_{\mathrm{m},E}$.
	
	In this section, we introduce the $L$-functions associated to symmetric powers and wedge products of $\mathrm{Kl}_n$, and compute their degree as rational functions in Theorem \ref{degree formula q} and \ref{degree formula}.
	
	\subsection{$L$-functions}
	\begin{definition}
		Let $\mathcal{F}$ be a lisse $\ell$-adic sheaf on $\mathbb{G}_{\mathrm{m},E}$. For $t\in|\mathbb{G}_{\mathrm{m},E}|$, let $F_t$ be the geometric Frobenius at $t$ and define
		\[\mathrm{deg}(t)=[\kappa(t):E],\]
		where $\kappa(t)$ is the residue field at $t$. The $L$-\textit{function} associated to $\mathcal{F}$ is defined by
		\begin{equation} \label{L-function def1}
			L(\mathbb{G}_\mathrm{m},\mathcal{F},T)=\prod_{t\in|\mathbb{G}_{\mathrm{m},E}|}\mathrm{det}\Big(1-F_tT^{\mathrm{deg}(t)},\mathcal{F}_{\bar{t}}\Big)^{-1}.	
		\end{equation}
	\end{definition}
	
	\begin{lemma}
		(1) The $L$-function in \eqref{L-function def1} is a rational function in $T$.
		
		(2) Let $k$ be a positive integer and take $\mathcal{F}$ to be either $\mathrm{Sym}^k\mathrm{Kl}_n$ or $\wedge^k\mathrm{Kl}_n$, we have
		\begin{equation} \label{degree to Swan 1}
			\mathrm{deg}~L(\mathbb{G}_\mathrm{m},\mathcal{F},T)=\mathrm{Swan}_\infty(\mathcal{F}).
		\end{equation}
	\end{lemma}
	\begin{proof}
		By Grothendieck trace formula \cite{De77}, we have
		\begin{equation} \label{Gro trace formula}
			L(\mathbb{G}_\mathrm{m},\mathcal{F},T)=\prod_{i=0}^{2}\mathrm{det}\Big(1-FT,H_c^i(\mathbb{G}_{\mathrm{m},\bar{\mathbb{F}}_p},\mathcal{F})\Big)^{(-1)^{i+1}},
		\end{equation}
		where $F$ is the geometric Frobenius of $E$. Hence the $L$-function is rational in $T$.
		
		It follows from \eqref{Gro trace formula} that
		\begin{equation} \label{deg to Euler}
			\mathrm{deg}~L(\mathbb{G}_\mathrm{m},\mathcal{F},T)=-\chi_c(\mathbb{G}_\mathrm{m},\mathcal{F}).
		\end{equation}
		By Grothendieck-Ogg-Shafarevich formula \cite{SGA5}, we have
		\begin{equation} \label{GOS formuls}
			\chi_c(\mathbb{G}_\mathrm{m},\mathcal{F})=-\mathrm{Swan}_0(\mathcal{F})-\mathrm{Swan}_\infty(\mathcal{F}).
		\end{equation}
		When $\mathcal{F}$ equals to either $\mathrm{Sym}^k\mathrm{Kl}_n$ or $\wedge^k\mathrm{Kl}_n$, since $\mathrm{Kl}_n$ is tamely ramified at $0$ by \cite[Theorem 4.1.1 (4)]{Ka88}, we find that
		\begin{equation} \label{Swan_0}
			\mathrm{Swan}_0(\mathcal{F})=0.
		\end{equation}
		Combining \eqref{deg to Euler}, \eqref{GOS formuls} and \eqref{Swan_0} together, we obtain \eqref{degree to Swan 1}.
	\end{proof}
	
	\subsection{Rank $q$ case}
	
	In this section, let $q>1$ be a power of $p$. We compute the degree of the $L$-function associated to $\mathrm{Sym}^k\mathrm{Kl}_q$ and $\wedge^k\mathrm{Kl}_q$ for any positive integer $k$.
	
	\begin{nota} \label{binom}
		Let $m\geq0$ be an integer. Define 
		\[D_m=\binom{m+q-1}{m},\quad P_m=\begin{cases}
			0, & p\nmid m \\
			\binom{m/p+q/p-1}{m/p}, & p\mid m
		\end{cases}\]
		\[D'_m=\binom{q}{m},\quad P'_m=\begin{cases}
			0, & p\nmid m \\
			\binom{q/p}{m/p}, & p\mid m
		\end{cases}\]
	\end{nota}
	
	\begin{theorem} \label{degree formula q}
		Let $q>1$ be a power of p. For any positive integer $k$ we have
		\begin{equation} \label{sym^k Kl_q}
			\mathrm{deg}~L(\mathbb{G}_\mathrm{m},\mathrm{Sym}^k\mathrm{Kl}_q,T)=\begin{cases}
				\frac{D_k}{q}, & p\nmid k \\
				\frac{q-1}{q^2}\Big(D_k-P_k\Big), & p\mid k
			\end{cases}
		\end{equation}
		\begin{equation} \label{wedge^k Kl_q}
			\mathrm{deg}~L(\mathbb{G}_\mathrm{m},\wedge^k\mathrm{Kl}_q,T)=\begin{cases}
				\frac{D'_k}{q}, & p\nmid k \\
				\frac{q-1}{q^2}\Big(D'_k-P'_k\Big), & p\mid k
			\end{cases}
		\end{equation}
	\end{theorem}
	\begin{proof}
		By \eqref{degree to Swan 1}, it suffices to compute the Swan conductor at $\infty$. We have known from the proof of Proposition \ref{image of generalized Kl_q} that $\rho_{\mathrm{Kl}_q,\infty}$ is isomorphic to a multiplicative translation of $\chi$ constructed in Theorem \ref{final consturction}. Since the Swan conductor is invariant under multiplicative translation, it suffices to compute $\mathrm{Swan}(\mathrm{Sym}^k\chi)$ and $\mathrm{Swan}(\wedge^k\chi)$.
		
		Keeping the notation in Proposition \ref{main of Galois}, we compute by definition that
		\begin{equation} \label{def of Swan sym}
			\mathrm{Swan}(\mathrm{Sym}^k\chi)=\frac{|G_1|}{|G|}(D_k-A_k)+\sum_{i=2}^{q+1}\frac{|G_i|}{|G|}(D_k-B_k)=\frac{D_k-A_k}{q+1}+\frac{D_k-B_k}{q(q+1)},
		\end{equation}
		\begin{equation} \label{def of Swan wedge}
			\mathrm{Swan}(\wedge^k\chi)=\frac{|G_1|}{|G|}(D'_k-A'_k)+\sum_{i=2}^{q+1}\frac{|G_i|}{|G|}(D'_k-B'_k)=\frac{D'_k-A'_k}{q+1}+\frac{D'_k-B'_k}{q(q+1)},
		\end{equation}
		where
		\[A_k=\mathrm{dim}(\mathrm{Sym}^k\chi)^{G_1},\quad \quad B_k=\mathrm{dim}(\mathrm{Sym}^k\chi)^{G_2},\]
		\[A'_k=\mathrm{dim}(\wedge^k\chi)^{G_1},\quad \quad B'_k=\mathrm{dim}(\wedge^k\chi)^{G_2}.\]
		
		By \eqref{rep of H}, the center $G_2\simeq\mathbb{F}_p$ acts on $\chi$ through a nontrivial additive character $\psi$ of $\mathbb{F}_p$. Hence $G_2$ acts on both $\mathrm{Sym}^k\chi$ and $\wedge^k\chi$ through $\psi^k$, so we have
		\begin{equation} \label{B_k}
			B_k=\begin{cases}
				0, & p\nmid k \\
				D_k, & p\mid k
			\end{cases},\quad
			B'_k=\begin{cases}
				0, & p\nmid k \\
				D'_k, & p\mid k
			\end{cases}
		\end{equation}
		
		Let $\tau$ (resp. $\tau'$) be the restriction of $\mathrm{Sym}^k\chi$ (resp. $\wedge^k\chi$) to $G_1$, then we have
		\begin{equation} \label{inner product}
			A_k=<\tau,\mathds{1}>=\frac{1}{pq^2}\sum_{g\in G_1}\mathrm{Tr}(g,\mathrm{Sym}^k\chi),\quad A'_k=<\tau',\mathds{1}>=\frac{1}{pq^2}\sum_{g\in G_1}\mathrm{Tr}(g,\wedge^k\chi).
		\end{equation}
		By Lemma \ref{rep of H and eigenvalues} (2), for $g\in G_1-G_2$, the eigenvalues of $g$ are all of the $p^\mathrm{th}$ roots of unity, each with multiplicity $\frac{q}{p}$. Listing the eigenvalues above as $\lambda_1,\cdots,\lambda_q$, we compute formally that
		\begin{equation} \label{sym trace}
			\begin{split}
				\sum_{k\geq0}\mathrm{Tr}(g,\mathrm{Sym}^k\chi)X^k=\sum_{k\geq0}\Big(\sum_{r_1+\cdots+r_q=k}\lambda_1^{r_1}\cdots\lambda_q^{r_q}\Big)X^k \\ =\sum_{r_1,\cdots,r_q\geq0}\prod_{i=1}^{q}(\lambda_iX)^{r_i}=\prod_{i=1}^{q}\sum_{r_i=0}^{\infty}(\lambda_iX)^{r_i} \\
				=\prod_{i=1}^{q}\frac{1}{1-\lambda_iX}=(1-X^p)^{-\frac{q}{p}}=(1+X^p+\cdots)^\frac{q}{p},
			\end{split}
		\end{equation}
		
		\begin{equation} \label{wedge trace}
			\begin{split}
				\sum_{k\geq0}\mathrm{Tr}(g,\wedge^k\chi)X^k=\sum_{k=0}^{q}\Big(\sum_{1\leq r_1<\cdots<r_k\leq q}\lambda_{r_1}\cdots\lambda_{r_k}\Big)X^k \\
				=\prod_{i=1}^{q}(1+\lambda_iX)=(1+X^p)^\frac{q}{p}.
			\end{split}
		\end{equation}
		We then deduce from \eqref{sym trace} and \eqref{wedge trace} that for $g\in G_1-G_2$,
		\begin{equation} \label{sym and wedge trace}
			\mathrm{Tr}(g,\mathrm{Sym}^k\chi)=P_k,\quad\mathrm{Tr}(g,\wedge^k\chi)=P'_k.
		\end{equation}
		
		Now we have calculated $A_k,A'_k,B_k,B'_k$ in \eqref{B_k}, \eqref{inner product} and \eqref{sym and wedge trace}. Applying the results to \eqref{def of Swan sym} and \eqref{def of Swan wedge}, we obtain \eqref{sym^k Kl_q} and \eqref{wedge^k Kl_q}.
	\end{proof}
	
	\subsection{General case}
	
	In this section, let $n=dq$ where $q>1$ is a power of $p$ and $p\nmid d$. We compute the degree of the $L$-function associated to $\mathrm{Sym}^k\mathrm{Kl}_n$ and $\wedge^k\mathrm{Kl}_n$ for any positive integer $k$.
	
	\begin{nota} \label{arithmetic information}
		Let $\zeta_d\in\bar{\mathbb{F}}_p$ be a primitive $d^\mathrm{th}$ root of unity and $\xi\in\bar{\mathbb{F}}_p$ be a primitive $d(q+1)^\mathrm{th}$ root of unity satisfying $\xi^{q+1}=\zeta_d$. Let $s$ be the order of $q^2$ in $(\mathbb{Z}/d(q+1)\mathbb{Z})^\times$. For $\mathbf{v}=(v_0,\cdots,v_{d-1})\in\mathbb{F}_p^{\oplus d}$ and $1\leq m\leq s$, define
		\begin{equation} \label{A_m(v)}
			A_m(\mathbf{v})=\sum_{i=0}^{d-1}v_i\xi^{i(q+q^{2m})}
		\end{equation}
		and
		\[R=\{\mathbf{v}\in\mathbb{F}_p^{\oplus d}~|~A_1(\mathbf{v})=\cdots=A_s(\mathbf{v})=0\}.\]
		If $\mathbf{v}\notin R$, define
		\[h(\mathbf{v})=\max\{m~|~A_m(\mathbf{v})\neq0\}.\]
		Finally, we know from the definition that the extension $\mathbb{F}_{q^{2s}}/\mathbb{F}_{q^2}$ is generated by $\xi$. For any $u\in\mathbb{F}_{q^{2s}}$ and $0\leq j\leq d-1$, define
		\begin{equation} \label{l_j(u)}
			\ell_j(u)=\mathrm{Tr}_{\mathbb{F}_{q^{2s}}/\mathbb{F}_{q^2}}(\xi^ju)=\sum_{i=0}^{s-1}(\xi^ju)^{q^{2i}}.
		\end{equation} 
	\end{nota}
	
	\begin{theorem} \label{degree formula}
		Let $n=dq$, where $q>1$ is a power of $p$ and $p\nmid d$. Keep all the notations in Notation \ref{binom} and \ref{arithmetic information}. For any positive integer $k$, we have
		\begin{equation} \label{sym^k Kl_n}
			\mathrm{deg}~L(\mathbb{G}_\mathrm{m},\mathrm{Sym}^k\mathrm{Kl}_n,T)=\frac{1}{d}\sum_{\mathbf{r}}S_\mathbf{r},
		\end{equation}
		\begin{equation} \label{wedge^k Kl_n}
			\mathrm{deg}~L(\mathbb{G}_\mathrm{m},\wedge^k\mathrm{Kl}_n,T)=\frac{1}{d}\sum_{\mathbf{r}}S'_\mathbf{r},
		\end{equation}
		where the summation is taken over all vectors
		\begin{equation} \label{sum over r}
			\mathbf{r}=(r_0,\cdots,r_{d-1})\in\mathbb{N}^{\oplus d},\quad\sum_{i=0}^{d-1}r_i=k,
		\end{equation}
		whose reduction modulo $p$ is denoted by $\bar{\mathbf{r}}\in\mathbb{F}_p^{\oplus d}$, and
		\begin{equation} \label{S_r}
			S_\mathbf{r}=\begin{cases}
				\frac{q^{2s}+q^{2h(\bar{\mathbf{r}})-1}}{(q+1)q^{2s}}\prod_{i=0}^{d-1}D_{r_i}, & \bar{\mathbf{r}}\notin R \\
				\frac{1}{q+1}\Big((\prod_{i=0}^{d-1}D_{r_i})-A_\mathbf{r}\Big), & \bar{\mathbf{r}}\in R
			\end{cases}
		\end{equation}
		\begin{equation} \label{S'_r}
			S'_\mathbf{r}=\begin{cases}
				\frac{q^{2s}+q^{2h(\bar{\mathbf{r}})-1}}{(q+1)q^{2s}}\prod_{i=0}^{d-1}D'_{r_i}, & \bar{\mathbf{r}}\notin R \\
				\frac{1}{q+1}\Big((\prod_{i=0}^{d-1}D'_{r_i})-A'_\mathbf{r}\Big), & \bar{\mathbf{r}}\in R
			\end{cases}
		\end{equation}
		where
		\[A_\mathbf{r}=\frac{1}{q^{2s}}\sum_{u\in\mathbb{F}_{q^{2s}}}~\prod_{0\leq i\leq d-1,~\ell_i(u)=0}D_{r_i}~\prod_{0\leq i\leq d-1,~\ell_i(u)\neq0}P_{r_i}.\]
		\[A'_\mathbf{r}=\frac{1}{q^{2s}}\sum_{u\in\mathbb{F}_{q^{2s}}}~\prod_{0\leq i\leq d-1,~\ell_i(u)=0}D'_{r_i}~\prod_{0\leq i\leq d-1,~\ell_i(u)\neq0}P'_{r_i}.\]
	\end{theorem}
	\begin{proof}
		We conclude the proof by Proposition \ref{reduction to y coordinate} and \ref{Swan of chi_r and chi'_r}.
	\end{proof}
	
	\begin{rem} \label{distinction with coprime case}
		The degree formula for $\mathrm{Sym}^k\mathrm{Kl}_n$ in the case $p\nmid n$ is computed by Fu-Wan in \cite[Theorem 3.1]{F-W05} as follows.
		\begin{equation} \label{coprime sym^k Kl_n}
			\mathrm{deg}~L(\mathbb{G}_\mathrm{m},\mathrm{Sym}^k\mathrm{Kl}_n,T)=\frac{\binom{k+n-1}{k}-d_k(n,p)}{n},\quad p\nmid n,
		\end{equation}
		where $d_k(n,p)$ denotes the number of vectors $\mathbf{j}=(j_0,\cdots,j_{n-1})\in\mathbb{N}^{\oplus n}$ satisfying
		\[\sum_{i=0}^{n-1}j_i=k,\quad\sum_{i=0}^{n-1}j_i\zeta_n^i=0,\quad\zeta_n\in\bar{\mathbb{F}}_p~\mathrm{is~a~primitive}~n^\mathrm{th}~\mathrm{root~of~unity}.\]
		
		Comparing \eqref{sym^k Kl_n} with $\eqref{coprime sym^k Kl_n}$, we find that they are essentially different since \eqref{sym^k Kl_n} contains more complicated arithmetic information of the finite field $\mathbb{F}_{q^{2s}}$. One exception is that when $k=2$, we have the following coincidence
		\begin{equation} \label{k=2}
			\mathrm{deg}~L(\mathbb{G}_\mathrm{m},\mathrm{Sym}^2\mathrm{Kl}_n,T)=\Big\lfloor\frac{n+1}{2}\Big\rfloor,\quad\mathrm{deg}~L(\mathbb{G}_\mathrm{m},\wedge^2\mathrm{Kl}_n,T)=\Big\lfloor\frac{n-1}{2}\Big\rfloor,\quad\forall~n\geq1.
		\end{equation}
		
		Moreover, Mieda showed in \cite{Mi21} that the degree formula for $\wedge^2\mathrm{Kl}_n$ in \eqref{k=2} actually implies the formal degree conjecture proposed by Hiraga-Ichino-Ikeda in \cite{H-I-I08}.
	\end{rem}
	
	\begin{prop} \label{reduction to y coordinate}
		Let $[d]:~\mathbb{G}_{\mathrm{m},y}\rightarrow\mathbb{G}_{\mathrm{m},x}$ be the Kummer cover in \eqref{Kummer cover}, which induces an exact sequence at $\infty$
		\[1\rightarrow I_y\rightarrow I_x\rightarrow\mathbb{Z}/d\mathbb{Z}\rightarrow1.\]
		Let $\chi$ be the representation of $I_y$ constructed in Theorem \ref{final consturction} and $\chi_i$ be the multiplicative translation of $\chi$ induced by $y\mapsto\zeta_d^iy$. For an index $\mathbf{r}=(r_0,\cdots,r_{d-1})\in\mathbb{N}^{\oplus d}$, define
		\begin{equation} \label{chi_r and chi'_r}
			\chi_\mathbf{r}=\bigotimes_{i=0}^{d-1}\mathrm{Sym}^{r_i}\chi_i,\quad\chi'_\mathbf{r}=\bigotimes_{i=0}^{d-1}\wedge^{r_i}\chi_i.
		\end{equation}
		Then we have
		\begin{equation} \label{sym to single}
			\mathrm{deg}~L(\mathbb{G}_\mathrm{m},\mathrm{Sym}^k\mathrm{Kl}_n,T)=\frac{1}{d}\sum_{\mathbf{r}}\mathrm{Swan}(\chi_\mathbf{r}),
		\end{equation}
		\begin{equation} \label{wedge to single}
			\mathrm{deg}~L(\mathbb{G}_\mathrm{m},\wedge^k\mathrm{Kl}_n,T)=\frac{1}{d}\sum_{\mathbf{r}}\mathrm{Swan}(\chi'_\mathbf{r}),
		\end{equation}
		where the summation is taken over all vectors $\mathbf{r}$ in \eqref{sum over r}.
	\end{prop}
	\begin{proof}
		According to Proposition \ref{general Kl_n}, there exists a $q$-dimensional representation $\lambda$ of $I_y$ pure of break $\frac{1}{q}$, such that
		\[\rho_{\mathrm{Kl}_n,\infty}\simeq\mathrm{Ind}_{I_y}^{I_x}\lambda.\]
		By Mackey decomposition, we have
		\[[d]^*\rho_{\mathrm{Kl}_n,\infty}=\mathrm{Res}_{I_y}^{I_x}\mathrm{Ind}_{I_y}^{I_x}\lambda\simeq\bigoplus_{i=0}^{d-1}\lambda_i,\]
		where $\lambda_i$ is the multiplicative translation of $\lambda$ induced by $y\mapsto\zeta_d^iy$. Then by \eqref{degree to Swan 1} we have
		\begin{equation} \label{coordinate transfer}
			\begin{split}
				\mathrm{deg}~L(\mathbb{G}_\mathrm{m},\mathrm{Sym}^k\mathrm{Kl}_n,T)=\mathrm{Swan}_{\infty,x}(\mathrm{Sym}^k\mathrm{Kl}_n)=\frac{1}{d}\mathrm{Swan}_{\infty,y}(\mathrm{Sym}^k[d]^*\mathrm{Kl}_n) \\
				=\frac{1}{d}\mathrm{Swan}(\mathrm{Sym}^k\mathrm{Res}_{I_y}^{I_x}\mathrm{Ind}_{I_y}^{I_x}\lambda)=\frac{1}{d}\mathrm{Swan}(\mathrm{Sym}^k\bigoplus_{i=0}^{d-1}\lambda_i).
			\end{split}
		\end{equation}
		
		For the same argument in the proof of Proposition \ref{image of generalized Kl_q}, $\lambda$ is isomorphic to a multiplicative translation of $\chi\otimes\rho_{\mathcal{L},\infty}$, where $\mathcal{L}$ is a Kummer sheaf which is tame at $\infty$. Since the Swan conductor is invariant under multiplicative translation and tensor product with a tame character, we can replace $\lambda$ in \eqref{coordinate transfer} by $\chi$, and then we obtain
		\begin{equation} \label{sym coordinate}
			\mathrm{deg}~L(\mathbb{G}_\mathrm{m},\mathrm{Sym}^k\mathrm{Kl}_n,T)=\frac{1}{d}\mathrm{Swan}(\mathrm{Sym}^k\bigoplus_{i=0}^{d-1}\chi_i).
		\end{equation}
		We can similarly show that
		\begin{equation} \label{wedge coordinate}
			\mathrm{deg}~L(\mathbb{G}_\mathrm{m},\wedge^k\mathrm{Kl}_n,T)=\frac{1}{d}\mathrm{Swan}(\wedge^k\bigoplus_{i=0}^{d-1}\chi_i).
		\end{equation}
		
		We conclude the proof by \eqref{sym coordinate}, \eqref{wedge coordinate} and the following decomposition
		\[\mathrm{Sym}^k\bigoplus_{i=0}^{d-1}\chi_i=\bigoplus_\mathbf{r}\chi_\mathbf{r},\quad\wedge^k\bigoplus_{i=0}^{d-1}\chi_i=\bigoplus_\mathbf{r}\chi'_\mathbf{r},\]
		where the summation is taken over all vectors $\mathbf{r}$ in \eqref{sum over r}.
	\end{proof}
	
	\begin{prop} \label{Swan of chi_r and chi'_r}
		We have the following formulas
		\[\mathrm{Swan}(\chi_\mathbf{r})=S_\mathbf{r},\quad\mathrm{Swan}(\chi'_\mathbf{r})=S'_\mathbf{r},\]
		where $\chi_\mathbf{r},\chi'_\mathbf{r}$ are defined in \eqref{chi_r and chi'_r} and $S_\mathbf{r},S'_\mathbf{r}$ are defined in \eqref{S_r}, \eqref{S'_r} respectively.
	\end{prop}
	
	\begin{rem}
		We describe the main ideas of the proof of Proposition \ref{Swan of chi_r and chi'_r} as follows.
		
		We first construct a series of Galois extensions $L_i/F$ which is conjugate to the one in Construction \ref{Galois extension}, so that each $\chi_i$ factors through $\mathrm{Gal}(L_i/F)$. We then show in Lemma \ref{factor through} that there exists a Galois subextension $M_\mathbf{r}\subseteq L=L_0\cdots L_{d-1}$, such that $\chi_\mathbf{r},\chi'_\mathbf{r}$ factor through $\mathrm{Gal}(M_\mathbf{r}/F)$. Next, we determine the ramification filtration of $\mathrm{Gal}(M_\mathbf{r}/F)$ by \eqref{ramification of G} and \eqref{ramification of H}. Finally, we compute $\mathrm{Swan}(\chi_\mathbf{r}),\mathrm{Swan}(\chi'_\mathbf{r})$ using the ramification filtration of $\mathrm{Gal}(M_\mathbf{r}/F)$.
	\end{rem}
	
	\begin{con} \label{generalized Galois extension}
		Let $z=y^{-1}$ be the coordinate at $\infty$ and set $z=t^{q+1}$. Define
		\[F=\bar{\mathbb{F}}_p((z)),\quad N=F(t).\]
		For $0\leq i\leq d-1$, choose $\alpha_i,\gamma_i$ satisfying
		\begin{equation} \label{translated extensions}
			\alpha_i^{q^2}-\alpha_i=\xi^it^{-1},\quad\gamma_i^p-\gamma_i=2(\xi^{dq}-\xi^d)\alpha_i^{q+1},
		\end{equation}
		where $\xi$ is defined in Notation \ref{arithmetic information} so that $\xi^d$ is actually a primitive $(q+1)^\mathrm{th}$ root of unity. Let
		\[M_i=N(\alpha_i),\quad M=M_0\cdots M_{d-1},\quad L_i=M_i(\gamma_i),\quad L=L_0\cdots L_{d-1}.\]
		Now for the index $\mathbf{r}=(r_0,\cdots,r_{d-1})$, define
		\[\gamma_\mathbf{r}=\sum_{i=0}^{d-1}r_i\gamma_i,\quad M_\mathbf{r}=M(\gamma_\mathbf{r}).\]
	\end{con}
	
	\begin{lemma} \label{factor through}
		The extension $M_\mathbf{r}/F$ is Galois, and $\chi_\mathbf{r},\chi'_\mathbf{r}$ factor through $\mathrm{Gal}(M_\mathbf{r}/F)$.
	\end{lemma}
	\begin{proof}
		Recall that $L_0/F$ is exactly the Galois extension in Construction \ref{Galois extension} by \eqref{gamma}. Then $L_0/F$ is Galois by Proposition \ref{main of Galois} and $\chi_0=\chi$ factors through $\mathrm{Gal}(L_0/F)$. Since $\chi_i$ is the multiplicative translation of $\chi$ induced by $y\mapsto\zeta_d^iy$, we find that $L_i/F$ is Galois and $\chi_i$ factors through $\mathrm{Gal}(L_i/F)$.
		
		Now $L/F$ is Galois and $\bigoplus_{i=0}^{d-1}\chi_i$ factors through $\mathrm{Gal}(L/F)$. To show that $\chi_\mathbf{r}$ and $\chi'_\mathbf{r}$ factor through $\mathrm{Gal}(M_\mathbf{r}/F)$, it suffices to study the subgroup $\mathrm{Gal}(L/M)\subseteq\mathrm{Gal}(L/F)$.
		
		Pick $\sigma\in\mathrm{Gal}(L/M)$, define $a_i\in\mathbb{F}_p$ by
		\[a_i=\sigma(\gamma_i)-\gamma_i.\]
		We know from \eqref{rep of H}, \eqref{beta to gamma} and \eqref{isomorphic to H} that $\chi(\sigma|_{L_0})$ is scalar multiplication by $\psi(\frac{a_0}{2})$, where $\psi:\mathbb{F}_p\rightarrow\bar{\mathbb{Q}}^\times_\ell$ is a fixed nontrivial character.
		
		Let $\theta_i:y\mapsto\zeta_d^iy$ be an automorphism of $F$ and pick an extension $\Theta_i$ of $\theta_i$ to $F^\mathrm{sep}$. By definition of multiplicative translation, we have
		\[\chi_i(\sigma|_{L_i})=\chi(\Theta_i^{-1}\circ\sigma|_{L_i}\circ\Theta_i).\]
		The exact construction in \eqref{translated extensions} allows us to pick an extension $\Theta_i$ which maps $\gamma_0$ to $\gamma_i$. Hence we have
		\[\chi_i(\sigma|_{L_i})=\chi(\Theta_i^{-1}\circ\sigma|_{L_i}\circ\Theta_i)=\chi(\gamma_0\mapsto\gamma_0+a_i),\]
		i.e. $\chi_i(\sigma|_{L_i})$ is scalar multiplication by $\psi(\frac{a_i}{2})$.
		
		From the computation above, we find that both $\chi_\mathbf{r}(\sigma)$ and $\chi'_\mathbf{r}(\sigma)$ are scalar multiplication by $\psi\Big(\frac{\sum_{i=0}^{d-1}r_ia_i}{2}\Big)$. Note that
		\[\sum_{i=0}^{d-1}r_ia_i=\sigma(\gamma_\mathbf{r})-\gamma_\mathbf{r},\]
		therefore $\chi_\mathbf{r}(\sigma)$ (resp. $\chi'_\mathbf{r}(\sigma)$) is trivial if and only if $\sigma\in\mathrm{Gal}(L/M_\mathbf{r})$.
		
		We have shown that
		\[\mathrm{Gal}(L/M_\mathbf{r})=\mathrm{Gal}(L/M)\cap\mathrm{Ker}(\chi_\mathbf{r}).\]
		Since $\mathrm{Gal}(L/M)$ and $\mathrm{Ker}(\chi_\mathbf{r})$ are both normal subgroups of $\mathrm{Gal}(L/F)$, we conclude that $\mathrm{Gal}(L/M_\mathbf{r})$ is normal and $M_\mathbf{r}/F$ is Galois, and $\chi_\mathbf{r},\chi'_\mathbf{r}$ factor through $\mathrm{Gal}(M_\mathbf{r}/F)$.
	\end{proof}
	
	\begin{lemma} \label{key}
		Keep all the notations in Notation \ref{arithmetic information}. Choose $w\in F^\mathrm{sep}$ such that
		\[w^{q^{2s}}-w=t^{-1},\]
		then $M=N(w)$ and $G=\mathrm{Gal}(M/N)\simeq(\mathbb{F}_{q^{2s}},+)$. The lower number ramification filtration of $G$ is given by
		\begin{equation} \label{ramification of G}
			G_0=G_1=G,\quad G_2=\{1\}.
		\end{equation}
	\end{lemma}
	\begin{proof}
		In Construction \ref{generalized Galois extension}, we may choose $\alpha_i$ to be
		\begin{equation} \label{N(w)}
			\alpha_i=\sum_{j=0}^{s-1}(\xi^iw)^{q^{2j}}.
		\end{equation}
		We easily check that such $\alpha_i$ satisfies \eqref{translated extensions}, so $M\subseteq N(w)$.
		
		We know from the definition of $s$ that the minimal polynomial of $\xi$ over $\mathbb{F}_{q^2}$ has degree $s$. Since $\xi$ is a root of $X^d-\xi^d\in\mathbb{F}_{q^2}[X]$, we find that $s\leq d$. We then deduce from \eqref{N(w)} that
		\begin{equation} \label{Vandermonde}
			\begin{pmatrix}
				\alpha_0\\
				\alpha_1\\
				\vdots\\
				\alpha_{s-1}
			\end{pmatrix}
			=
			\begin{pmatrix}
				1 & 1 & \cdots & 1\\
				\xi & \xi^{q^2} & \cdots & \xi^{q^{2s-2}}\\
				\vdots & \vdots & & \vdots\\
				\xi^{s-1} & (\xi^{q^2})^{s-1} & \cdots & (\xi^{q^{2s-2}})^{s-1}
			\end{pmatrix}
			\begin{pmatrix}
				w\\
				w^{q^2}\\
				\vdots\\
				w^{q^{2s-2}}
			\end{pmatrix}.
		\end{equation}
		The matrix in \eqref{Vandermonde} has Vandermonde determinant
		\[\prod_{0\leq j<k\leq s-1}\Big(\xi^{q^{2k}}-\xi^{q^{2j}}\Big),\]
		which is nonzero since $\xi,\xi^{q^2},\cdots,\xi^{q^{2(s-1)}}$ are pairwise distinct by definition of $s$. Therefore we have $N(w)\subseteq M$.
		
		We conclude that $M=N(w)$, and the lower number ramification filtration in \eqref{ramification of G} is given by Lemma \ref{lemma A-S}.
	\end{proof}
	
	\begin{lemma} \label{r and R}
		Keep all the notations in Notation \ref{arithmetic information}. Let $\bar{\mathbf{r}}$ be the reduction of $\mathbf{r}$ modulo $p$. Then the Galois extension $M_\mathbf{r}/M$ is trivial if and only if $\bar{\mathbf{r}}\in R$. When $\bar{\mathbf{r}}\notin R$, the lower number ramification filtration of $H=\mathrm{Gal}(M_\mathbf{r}/M)$ is given by
		\begin{equation} \label{ramification of H}
			H_0=H_1=\cdots=H_{1+q^{2h(\bar{\mathbf{r}})-1}}=H\simeq\mathbb{F}_p,\quad H_{2+q^{2h(\bar{\mathbf{r}})-1}}=\{1\}.
		\end{equation}
	\end{lemma}
	\begin{proof}
		Setting $c=2(\xi^{dq}-\xi^d)$ and applying \eqref{N(w)} to \eqref{translated extensions}, we have
		\begin{equation} \label{A-S equation}
			\begin{split}
				\gamma^p_\mathbf{r}-\gamma_\mathbf{r}=c\sum_{i=0}^{d-1}r_i\alpha_i^{q+1}=c\sum_{i=0}^{d-1}r_i\Big(\sum_{j=0}^{s-1}(\xi^iw)^{q^{2j}}\Big)^{q+1} \\
				=c\sum_{j,k=0}^{s-1}\Big(A_{k-j}(\bar{\mathbf{r}})\Big)^{q^{2j}}w^{q^{2j+1}+q^{2k}},
			\end{split}
		\end{equation}
		where $A_{k-j}(\bar{\mathbf{r}})$ is defined in Notation \ref{arithmetic information} and the lower index $k-j$ is viewed as modulo $s$.
		
		Let $\mathcal{P}=X^p-X\in M[X]$. When $k\leq j$, we have
		\begin{equation} \label{k<j}
			c\Big(A_{k-j}(\bar{\mathbf{r}})\Big)^{q^{2j}}w^{q^{2j+1}+q^{2k}}\equiv c\Big(A_{k-j}(\bar{\mathbf{r}})\Big)^{q^{2j-2k}}w^{1+q^{2j-2k+1}}\mod\mathcal{P}(M).
		\end{equation}
		Moreover, we compute that
		\begin{equation} \label{index transfer}
			\Big(A_{k-j}(\bar{\mathbf{r}})\Big)^{q^{2j-2k}}=\sum_{i=0}^{d-1}r_i\xi^{i(1+q^{2j-2k+1})}=\Big(A_{j-k+1}(\bar{\mathbf{r}})\Big)^{q^{2s-1}}.
		\end{equation}
		When $k>j$, using $c^q=-c$ we have
		\begin{equation} \label{k>j}
			c\Big(A_{k-j}(\bar{\mathbf{r}})\Big)^{q^{2j}}w^{q^{2j+1}+q^{2k}}\equiv -c\Big(A_{k-j}(\bar{\mathbf{r}})\Big)^{q^{2s-1}}w^{1+q^{2k-2j-1}}\mod\mathcal{P}(M).
		\end{equation}
		Applying \eqref{k<j}, \eqref{index transfer} and \eqref{k>j} to \eqref{A-S equation}, we have
		\begin{equation} \label{mod P(M)}
			\gamma^p_\mathbf{r}-\gamma_\mathbf{r}\equiv c\sum_{i=1}^{s}\Big(A_i(\bar{\mathbf{r}})\Big)^{q^{2s-1}}w^{1+q^{2i-1}}\mod\mathcal{P}(M).
		\end{equation}
		
		If $\bar{\mathbf{r}}\in R$, then $\gamma_\mathbf{r}\in M$ by \eqref{mod P(M)} and $M_\mathbf{r}=M$. Otherwise we conclude by Lemma \ref{lemma A-S}.
	\end{proof}
	
	\begin{proof} [Proof of Proposition \ref{Swan of chi_r and chi'_r}]
		First we suppose that $\bar{\mathbf{r}}\notin R$. Let $J=\mathrm{Gal}(M_\mathbf{r}/F)$, then by \eqref{ramification of G}, \eqref{ramification of H} and Herbrand's theorem we have
		\begin{equation} \label{ramification of J}
			J_0=J,\quad J_1=\mathrm{Gal}(M_\mathbf{r}/N),\quad J_2=\cdots=J_{1+q^{2h(\bar{\mathbf{r}})-1}}\simeq\mathbb{F}_p,\quad J_{2+q^{2h(\bar{\mathbf{r}})-1}}=\{1\},
		\end{equation}
		where $|J|=pq^{2s}(q+1)$ and $|J_1|=pq^{2s}$.
		
		In the proof of Lemma \ref{factor through}, we have shown that $\chi_\mathbf{r}(\sigma)$ is scalar multiplication by $\psi(\frac{\sigma(\gamma_\mathbf{r})-\gamma_\mathbf{r}}{2})$ for any $\sigma\in J_2=\mathrm{Gal}(M_\mathbf{r}/M)$, where $\psi:\mathbb{F}_p\rightarrow\bar{\mathbb{Q}}^\times_\ell$ is a fixed nontrivial character. Since $\bar{\mathbf{r}}\notin R$, there exists $\sigma\in J_2$ such that $\sigma(\gamma_\mathbf{r})\neq\gamma_\mathbf{r}$ by Lemma \ref{r and R}. We then conclude that
		\begin{equation} \label{r notin R fixed space}
			\chi_\mathbf{r}^{J_1}=\chi_\mathbf{r}^{J_2}=\cdots=\chi_\mathbf{r}^{J_{1+q^{2h(\bar{\mathbf{r}})-1}}}=0.
		\end{equation}
		
		Combining \eqref{ramification of J} and \eqref{r notin R fixed space} together, we compute by definition that
		\begin{equation} \label{r not in R Swan}
			\begin{split}
				\mathrm{Swan}(\chi_\mathbf{r})=\sum_{i=1}^{1+q^{2h(\bar{\mathbf{r}})-1}}\frac{|J_i|}{|J|}(\mathrm{dim}\chi_\mathbf{r}-\mathrm{dim}\chi_\mathbf{r}^{J_i}) \\
				=\Big(\frac{|J_1|}{|J|}+q^{2h(\bar{\mathbf{r}})-1}\frac{|J_2|}{|J|}\Big)\mathrm{dim}\chi_\mathbf{r}=\frac{q^{2s}+q^{2h(\bar{\mathbf{r}})-1}}{(q+1)q^{2s}}\prod_{i=0}^{d-1}D_{r_i}.
			\end{split}
		\end{equation}
		
		Now suppose that $\bar{\mathbf{r}}\in R$. Then we have $M_\mathbf{r}=M$, and the lower number ramification filtration of $I=\mathrm{Gal}(M/F)$ is given as follows by \eqref{ramification of G}.
		\[I_0=I,\quad I_1=\mathrm{Gal}(M/N),\quad I_2=\{1\},\]
		where $|I|=q^{2s}(q+1)$ and $|I_1|=q^{2s}$. We then compute by definition that
		\begin{equation} \label{r in R Swan}
			\mathrm{Swan}(\chi_\mathbf{r})=\frac{|I_1|}{|I|}(\mathrm{dim}\chi_\mathbf{r}-\mathrm{dim}\chi_\mathbf{r}^{I_1})=\frac{1}{q+1}(\prod_{i=0}^{d-1}D_{r_i}-\mathrm{dim}\chi_\mathbf{r}^{I_1}).
		\end{equation}
		
		Let $\tau$ be the restriction of $\chi_\mathbf{r}$ to $I_1$, we have
		\begin{equation} \label{r in R fixed space}
			\mathrm{dim}\chi_\mathbf{r}^{I_1}=<\tau,\mathds{1}>=\frac{1}{|I_1|}\sum_{g\in I_1}\mathrm{Tr}(g,\chi_\mathbf{r})=\frac{1}{q^{2s}}\sum_{u\in\mathbb{F}_{q^{2s}}}\mathrm{Tr}(\sigma_u,\chi_\mathbf{r}),
		\end{equation}
		where $\sigma_u\in I_1$ is defined by $\sigma_u(w)=w+u$. Note that by \eqref{l_j(u)} and \eqref{N(w)}, we have
		\[\sigma_u(\alpha_i)=\alpha_i+\ell_i(u).\]
		Pick a lifting $\widetilde{\sigma}_u\in\mathrm{Gal}(L/N)$ of $\sigma_u$ and define
		\[a_i=\widetilde{\sigma}_u(\gamma_i)-\gamma_i.\]
		
		For $0\leq i\leq d-1$, if $\ell_i(u)=0$, then $\widetilde{\sigma}_u|_{L_i}\in\mathrm{Gal}(L_i/M_i)\simeq\mathbb{F}_p$ and $a_i\in\mathbb{F}_p$. In this case, we know from the proof of Lemma \ref{factor through} that $\chi_i(\widetilde{\sigma}_u|_{L_i})$ is scalar multiplication by $\psi(\frac{a_i}{2})$. We then have
		\begin{equation} \label{l_i(u)=0}
			\mathrm{Tr}(\widetilde{\sigma}_u|_{L_i},\mathrm{Sym}^{r_i}\chi_i)=\psi(\frac{r_ia_i}{2})D_{r_i}.
		\end{equation}
		If $\ell_i(u)\neq0$, then $\widetilde{\sigma}_u|_{L_i}$ is not in the center of the Heisenberg group $\mathrm{Gal}(L_i/N)$ of order $pq^2$. In this case we conclude by \eqref{sym and wedge trace} that
		\begin{equation} \label{l_i(u) neq 0}
			\mathrm{Tr}(\widetilde{\sigma}_u|_{L_i},\mathrm{Sym}^{r_i}\chi_i)=P_{r_i}.
		\end{equation}
		Since
		\[\chi_\mathbf{r}=\bigotimes_{i=0}^{d-1}\mathrm{Sym}^{r_i}\chi_i,\]
		we deduce from \eqref{l_i(u)=0} and \eqref{l_i(u) neq 0} that
		\begin{equation} \label{trace of sigma_u}
			\mathrm{Tr}(\sigma_u,\chi_\mathbf{r})=\prod_{i=0}^{d-1}\mathrm{Tr}(\widetilde{\sigma}_u|_{L_i},\mathrm{Sym}^{r_i}\chi_i)=\prod_{0\leq i\leq d-1,~\ell_i(u)=0}\psi(\frac{r_ia_i}{2})D_{r_i}\prod_{0\leq i\leq d-1,~\ell_i(u)\neq0}P_{r_i}.
		\end{equation}
		
		Since $\bar{\mathbf{r}}\in R$, we have $\gamma_\mathbf{r}^p=\gamma_\mathbf{r}$ by \eqref{A-S equation}, hence $\gamma_\mathbf{r}\in\mathbb{F}_p$. If $p\mid r_i$ whenever $\ell_i(u)\neq0$, then we have
		\[\sum_{0\leq i\leq d-1,~\ell_i(u)=0}r_ia_i=\sum_{i=0}^{d-1}r_ia_i=\widetilde{\sigma}_u(\gamma_\mathbf{r})-\gamma_\mathbf{r}=0,\]
		and \eqref{trace of sigma_u} is reduced to
		\begin{equation} \label{trace of sigma_u reduced}
			\mathrm{Tr}(\sigma_u,\chi_\mathbf{r})=\prod_{0\leq i\leq d-1,~\ell_i(u)=0}D_{r_i}\prod_{0\leq i\leq d-1,~\ell_i(u)\neq0}P_{r_i}.
		\end{equation}
		Otherwise there exists an index $i$ such that $\ell_i(u)\neq0$ and $p\nmid r_i$, then \eqref{trace of sigma_u} can also be reduced to \eqref{trace of sigma_u reduced} since $P_{r_i}=0$ by definition.
		
		Combining \eqref{r not in R Swan}, \eqref{r in R Swan}, \eqref{r in R fixed space} and \eqref{trace of sigma_u reduced} together, we have shown that $\mathrm{Swan}(\chi_\mathbf{r})$ coincides with $S_\mathbf{r}$. Replacing $D_{r_i},P_{r_i}$ by $D'_{r_i},P'_{r_i}$, we find that $\mathrm{Swan}(\chi'_\mathbf{r})$ coincides with $S'_\mathbf{r}$.
	\end{proof}
	
	\section{Applications to orthogonal simple wild parameters} \label{Applications to orthogonal simple wild parameters}
	
	In this section, let $N\geq7$ be a positive integer and set $r=\Big\lfloor\frac{N-1}{2}\Big\rfloor$. All the representations are considered over $\bar{\mathbb{Q}}_\ell$.
	
	We first classify orthogonal simple wild parameters in Theorem \ref{classification}, and then we apply the classification results to compute the Swan conductors of spin representations in Proposition \ref{(p,r)=1} (resp. Theorem \ref{application theorem}) when $p\nmid r$ (resp. $p\mid r$).
	\subsection{Classification of orthogonal simple wild parameters} \label{classification of orthogonal}
	\begin{theorem} \label{classification}
		(1) A continuous homomorphism $\phi:I\to\mathrm{SO}_N$ with finite image is a simple wild parameter if and only if there exists an irreducible orthogonal representation $\tau$ of $I$, such that
		\begin{equation}\label{standard decomposition}
			\mathrm{Std}\circ\phi\simeq
			\begin{cases}
				\tau\oplus\varepsilon,&N=2r+1\\
				\tau\oplus\varepsilon\oplus\mathds{1},&N=2r+2
			\end{cases}
		\end{equation}
		where $\mathrm{Std}$ is the standard representation, $\varepsilon$ is the unique nontrivial quadratic character of $I$, and
		\begin{equation}\label{properties of tau}
			\dim\tau=2r,\quad\det\tau=\varepsilon,\quad
			\mathrm{Swan}(\tau)=1.
		\end{equation}
		
		(2) Choose a tame character $\omega:I\rightarrow\bar{\mathbb{Q}}_\ell^\times$ satisfying $\omega^{2r}=\varepsilon$. Then $\tau\otimes\omega$ is isomorphic to a multiplicative translation of $\rho_{\mathrm{Kl}_{2r},\infty}$.
	\end{theorem}
	
	\begin{rem}
		By definition, $\phi$ is called a simple wild parameter if
		\begin{equation} \label{original simple wild condition}
			\mathfrak{so}_N^{I}=0,\quad\mathrm{Swan}(\mathfrak{so}_N)=\mathrm{rank}(\mathrm{SO}_N)=\Big\lfloor\frac{N}{2}\Big\rfloor.
		\end{equation}
		It is a classical result that $\mathrm{Ad}\simeq\wedge^2\mathrm{Std}$ as representations of $\mathrm{SO}_N$, where $\mathrm{Ad}$ denotes the adjoint representation. Let $V=\mathrm{Std}\circ\phi$, then the simple wild parameter condition \eqref{original simple wild condition} becomes
		\begin{equation} \label{simple wild condition of SO_N}
			(\wedge^2V)^{I}=0,\quad\mathrm{Swan}(\wedge^2V)=\Big\lfloor\frac{N}{2}\Big\rfloor.
		\end{equation}
		In the later proof, we will always consider the representation $\wedge^2V$ and use the condition \eqref{simple wild condition of SO_N}.
	\end{rem}
	
	\begin{rem}
		We describe the main ideas of the proof of Theorem \ref{classification} as follows.
		
		The key point is Proposition \ref{Swan=1} claiming that if $\phi$ is a simple wild parameter, then $V=\mathrm{Std}\circ\phi$ has Swan conductor $1$. We immediately deduce that $V$ is the direct sum of an irreducible representation $\tau$ pure of slope $(\dim\tau)^{-1}$ and some tame characters. The determinant and multiplicity free conditions in Proposition \ref{det epsilon} and Lemma \ref{multi free} then give the decomposition in \eqref{standard decomposition}.
	\end{rem}
	
	\begin{lemma} \label{non self-dual}
		\cite[Proposition 9.1.11]{St12} Let $G$ be a nontrivial finite group of odd order and $K$ be an algebraically closed field of characteristic $0$. Then any nontrivial irreducible $K$-representation of $G$ is not self-dual.
	\end{lemma}
	
	\begin{prop}\label{det epsilon}
		Let $G$ be a finite group and $H\triangleleft G$ be a normal subgroup of odd order such that $G/H$ is nontrivial and cyclic. Choose $g\in G$ whose image in $G/H$ is a generator. Let $V$ be an irreducible orthogonal $\bar{\mathbb{Q}}_\ell$-representation of $G$ satisfying $V^H=0$.
		
		(1) Each irreducible constituent of $V|_H$ has multiplicity one.	    	
		
		(2) There exist a positive integer $m$ and an irreducible $H$-module $W$ such that
		\begin{equation}\label{cyclic decomposition}
			V|_H=\bigoplus_{i=0}^{2m-1}g^iW,\quad g^{2m}W=W,\quad (g^iW)^\vee\simeq g^{i+m}W. 
		\end{equation}
		In particular, $\dim V=2m\cdot\dim W$ is even. Moreover, we have $\det W(g^{2m})=1$.
		
		(3) The order of $G/H$ is even. Let $\pi:G\rightarrow G/H$ be the natural map and $\varepsilon_{G/H}$ be the unique nontrivial quadratic character of $G/H$. Then we have
		\[\det V=\varepsilon_{G/H}\circ\pi.\]
	\end{prop}
	\begin{proof}
		We first prove (1).
		
		Since $H$ is normal in $G$, we can define a linear transformation
		\[\sigma:\End_HV\rightarrow\End_HV,\quad M\mapsto gMg^{-1}.\]
		Let $r=|G/H|$, then $\sigma^r$ is identity since $M\in\End_HV$ commutes with $g^r\in H$. Therefore $\sigma$ is diagonalizable. Let $\Lambda$ be the set of eigenvalues of $\sigma$, we have
		\[\End_HV\simeq\bigoplus_{\lambda\in\Lambda}E_\lambda,\quad E_\lambda=\{M\in\End_HV~|~gMg^{-1}=\lambda M\}.\]
		
		For nonzero $M\in E_\lambda$, we deduce from $gM=\lambda Mg$ that $\Ker M$ and $\mathrm{Im}M$ are $G$-submodules of $V$. Hence $\Ker M=0$ and $\mathrm{Im}M=V$ by irreducibility of $V$. Then $M$ is invertible and $\lambda^{-1}\in\Lambda$. For nonzero $M\in E_\lambda$ and $M'\in E_{\lambda'}$, we have $gMM'g^{-1}=\lambda\lambda'MM'$ and $MM'$ is invertible, hence $\lambda\lambda'\in\Lambda$.
		
		The discussion above shows that $\Lambda$ is a subgroup of the group of $r^\mathrm{th}$ roots of unity. Let $\lambda_0$ be a generator of $\Lambda$ and choose a nonzero $M_0\in E_{\lambda_0}$, then we have
		\[gM_0^iM^{-1}g^{-1}=\lambda_0^i\lambda_0^{-i}M_0^iM^{-1}=M_0^iM^{-1},\quad\forall~i~\mathrm{and}~M\in E_{\lambda_0^i}.\]
		Hence $M_0^iM^{-1}\in\End_GV\simeq\bar{\mathbb{Q}}_\ell$ by irreducibility of $V$.
		
		We find that $\End_HV$ is a commutative $\bar{\mathbb{Q}}_\ell$-algebra generated by $M_0$. The commutativity then forces each irreducible constituent of $V|_H$ to have multiplicity one by Schur's lemma.
		
		Next, we show (2).
		
		Since $V^H=0$, we can pick a nontrivial irreducible $H$-submodule $W\subseteq V|_H$, then $g^iW$ is also an irreducible submodule of $V|_H$ because $H$ is normal in $G$. Let $n$ be the smallest positive integer such that $g^nW=W$, we then conclude by (1) and irreducibility of $V$ that
		\[V|_H=\bigoplus_{i=0}^{n-1}g^iW.\]
		
		By Lemma \ref{non self-dual}, $W$ is not self-dual. However, $V$ is self-dual by orthogonality, hence there exists a positive integer $m<n$ such that $W^\vee\simeq g^mW$. Taking duality again, we find that
		\[W\simeq W^{\vee\vee}\simeq g^{2m}W.\]
		We then conclude from the definition of $n$ and $0<m<n$ that $n=2m$, hence \eqref{cyclic decomposition} holds.
		
		By definition of orthogonality, there exists a symmetric, nondegenerate and $G$-invariant bilinear form $<~,~>$ on $V\times V$. For fixed $0\leq i\leq n-1$, the mapping
		\begin{equation} \label{bilinear}
			w\mapsto~<w,~>|_{W\times g^iW}
		\end{equation}
		defines an $H$-homomorphism from $W$ to $(g^iW)^\vee=g^{i+m}W$. By Schur's lemma, the homomorphism in \eqref{bilinear} is zero except for $i=m$, i.e. $W$ is orthogonal to $g^iW$ except for $i=m$. 
		
		We can then define a nondegenerate bilinear form $B(~,~)$ on $W\times W$ by setting
		\[B(v,w)=<v,g^mw>,\quad v,w\in W.\]
		We deduce from the symmetric and $G$-invariant properties of $<~,~>$ that
		\[B(v,w)=B(g^{2m}w,v),\quad\forall~v,w\in W,\]
		hence $\det W(g^{2m})=1$.
		
		Finally, we prove (3).
		
		Note that $n=2m$ divides $r=|G/H|$ by $g^rW=W$, hence $|G/H|$ is even. Since $\det V(G)\subseteq\{\pm1\}$ by orthogonality and $|H|$ is odd, the restriction of $\det V$ to $H$ is trivial. Therefore it suffices to show that $\det V(g)=-1$.
		
		Choose a basis $\mathcal{E}$ of $W$, then $\mathcal{E},g\mathcal{E},\cdots,g^{2m-1}\mathcal{E}$ is a basis of $V$. The matrix of $g$ under this basis is the following block matrix, where $A$ is the matrix of $g^{2m}$ under $\mathcal{E}$ with $\det A=1$ by (2).
		\[\begin{pmatrix}
			0 & & & A \\
			I & 0 & & \\
			& \ddots & \ddots & \\
			& & I & 0
		\end{pmatrix}\]
		Note that $\dim W$ is odd since $|H|$ is odd. We then conclude the proof by
		\[\det V(g)=(-1)^{(2m-1)\dim W}\det A=-\det A=-1.\]
	\end{proof}
	
	\begin{lemma}
		Let $V,U$ be finite-dimensional representations of $I$. Assume that $V$ and $U$ factor through a common finite group $G$.
		
		(1) When $V$ is self-dual, we have the following equality
		\begin{equation} \label{End and wedge of swan}
			\mathrm{Swan}(\End V)=2\mathrm{Swan}(\wedge^2V)+\mathrm{Swan}(V).
		\end{equation}
		
		(2) When $\dim V=\dim U$, we have the following inequality
		\begin{equation} \label{tensor of swan}
			2~\mathrm{Swan}(V\otimes U)\geq\mathrm{Swan}(\End V)+\mathrm{Swan}(\End U).
		\end{equation}	
	\end{lemma}
	\begin{proof}
		We first prove (1).
		
		Recall the following classical result of characters of $\mathrm{Sym}^2$ and $\wedge^2$ in representation.
		\[\chi_{\mathrm{Sym}^2V}(g)=\frac{\chi_V(g)^2+\chi_V(g^2)}{2},\quad\chi_{\wedge^2V}(g)=\frac{\chi_V(g)^2-\chi_V(g^2)}{2},\quad\forall~g\in G.\]
		Hence we have
		\begin{equation} \label{Sym and wedge}
			\chi_{\mathrm{Sym}^2V}(g)=\chi_{\wedge^2V}(g)+\chi_V(g^2),\quad\forall~g\in G.
		\end{equation}
		
		Let $\{G_i\}_{i\geq 0}$ be the lower number ramification groups of $G$ and $s$ be the largest integer such that $G_s$ is nontrivial. For fixed $1\leq i\leq s$, summing over $G_i$ on both sides of \eqref{Sym and wedge} and using the fact that $g\mapsto g^2$ is a bijection of $G_i$ since $|G_i|$ is odd, we have
		\[<\chi_{\mathrm{Sym}^2V|_{G_i}},\mathds{1}>=<\chi_{\wedge^2V|_{G_i}},\mathds{1}>+<\chi_{V|_{G_i}},\mathds{1}>,\]
		i.e.
		\begin{equation} \label{dim Sym and wedge}
			\dim(\mathrm{Sym}^2V)^{G_i}=\dim(\wedge^2V)^{G_i}+\dim V^{G_i}.
		\end{equation}
		
		Combining \eqref{dim Sym and wedge} with the fact
		\[\dim\mathrm{Sym}^2V=\dim\wedge^2V+\dim V,\]
		we obtain that
		\[\mathrm{codim}(\mathrm{Sym}^2V)^{G_i}=\mathrm{codim}(\wedge^2V)^{G_i}+\mathrm{codim}V^{G_i}.\]
		Therefore we compute that
		\begin{equation} \label{Swan of Sym and wedge}
			\begin{split}
				\mathrm{Swan}(\mathrm{Sym}^2V)=\sum_{i=1}^{s}\frac{|G_i|}{|G_0|}\mathrm{codim}(\mathrm{Sym}^2V)^{G_i} \\
				=\sum_{i=1}^{s}\frac{|G_i|}{|G_0|}(\mathrm{codim}(\wedge^2V)^{G_i}+\mathrm{codim}V^{G_i}) \\
				=\mathrm{Swan}(\wedge^2V)+\mathrm{Swan}(V).
			\end{split}
		\end{equation}
		
		Since $V$ is self-dual, we have
		\begin{equation} \label{decomposition of End V}
			\End V\simeq V^\vee\otimes V\simeq V\otimes V\simeq(\mathrm{Sym}^2V\oplus\wedge^2V).
		\end{equation}
		We then conclude the proof of (1) by \eqref{Swan of Sym and wedge} and \eqref{decomposition of End V}.
		
		Next, we show (2).
		
		For fixed $1\leq i\leq s$, let $\{W_{i,\alpha}\}_\alpha$ be all pairwise nonisomorphic irreducible representations of $G_i$. Write
		\[V^\vee|_{G_i}\simeq\bigoplus_\alpha W_{i,\alpha}^{\oplus x_{i,\alpha}},\quad U|_{G_i}\simeq\bigoplus_\alpha W_{i,\alpha}^{\oplus y_{i,\alpha}},\quad x_{i,\alpha},y_{i,\alpha}\in\mathbb{N}.\]
		Then we have
		\[\dim\End_{G_i}V=\dim\End_{G_i}V^\vee=\sum_{\alpha}x_{i,\alpha}^2,\quad\dim\End_{G_i}U=\sum_{\alpha}y_{i,\alpha}^2,\]
		\[\dim(V\otimes U)^{G_i}=\dim\Hom_{G_i}(V^\vee,U)=\sum_{\alpha}x_{i,\alpha}y_{i,\alpha},\]
		from which we obtain
		\begin{equation} \label{dim of V U}
			\dim\End_{G_i}V+\dim\End_{G_i}U\geq2\dim(V\otimes U)^{G_i}.
		\end{equation}
		
		Since $\dim V=\dim U$, we deduce from \eqref{dim of V U} that
		\begin{equation} \label{codim of V U}
			2~\mathrm{codim}(V\otimes U)^{G_i}\geq\mathrm{codim}(\End V)^{G_i}+\mathrm{codim}(\End U)^{G_i}.
		\end{equation}
		Summing over $1\leq i\leq s$ on both sides of \eqref{codim of V U} as in \eqref{Swan of Sym and wedge}, we obtain \eqref{tensor of swan}.
	\end{proof}
	
	\begin{lemma} \label{multi free}
		Let $V$ be a finite-dimensional orthogonal representation of $I$ such that the image of $I$ is finite. If $(\wedge^2V)^{I}=0$, then each irreducible constituent of $V$ is orthogonal and has multiplicity one.
	\end{lemma}
	\begin{proof}
		Write the decomposition of $V$ as
		\[V\simeq\bigoplus_{i=1}^{n}V_i,\]
		where each $V_i$ is irreducible. Note that we do not assume that $V_1,\cdots,V_n$ are pairwise nonisomorphic. We then have
		\[\wedge^2V\simeq\bigoplus_{i=1}^{n}\wedge^2V_i\oplus\bigoplus_{1\leq i<j\leq n}V_i\otimes V_j.\]
		We then deduce from $(\wedge^2V)^{I}=0$ that
		\[(\wedge^2V_1)^{I}=\cdots=(\wedge^2V_n)^{I}=0,\quad(V_i\otimes V_j)^{I}=0,\quad\forall~1\leq i<j\leq n.\]
		
		Since $V$ is self-dual by orthogonality, we find that each $V_i^\vee$ is isomorphic to $V_j$ for some $j$. If $i\neq j$, we may assume that $i<j$ (otherwise we take the duality), and then
		\[\Hom_{I}(V_i^\vee,V_j)\simeq(V_i\otimes V_j)^{I}=0,\]
		a contradiction by Schur's lemma. Therefore each $V_i$ is self-dual and has multiplicity one.
		
		For orthogonality, note that each irreducible self-dual representation is either orthogonal or symplectic. The symplectic case is excluded by $(\wedge^2V_i)^{I}=0$, hence each $V_i$ is orthogonal.
	\end{proof}
	
	\begin{prop} \label{Swan=1}
		Let $\phi:I\to\mathrm{SO}_N$ be a simple wild parameter and $V=\mathrm{Std}\circ\phi$. Then we have
		\[\mathrm{Swan}(V)=1.\]
	\end{prop}
	\begin{proof}
		Let $G=\phi(I)$ and $\{G_i\}_{i\geq0}$ be the lower number ramification subgroups of $G$. For fixed $i\geq1$ such that $G_i$ is nontrivial, $G_i$ is a $p$-group hence has odd order. Then by Lemma \ref{non self-dual}, there exists an integer $t_i\geq0$ and a $G_i$-submodule $U_i\subseteq V|_{G_i}$, such that
		\begin{equation} \label{decomposition of V_i}
			V|_{G_i}\simeq\mathds{1}^{\oplus t_i}\oplus U_i\oplus U_i^\vee,
		\end{equation}
		where $U_i$ and $U_i^\vee$ have no irreducible constituents in common, and $U_i$ has no trivial submodules. We then have
		\begin{equation} \label{wedge^2 V_i}
			\wedge^2V|_{G_i}\simeq\wedge^2\mathds{1}^{\oplus t_i}\oplus U_i^{\oplus t_i}\oplus (U_i^\vee)^{\oplus t_i}\oplus\wedge^2 U_i\oplus\wedge^2 U_i^\vee\oplus U_i\otimes U_i^\vee.
		\end{equation}
		
		Now we have
		\begin{equation} \label{wedge^2 U_i}
			(U_i^{\oplus t_i})^{G_i}=\Hom_{G_i}(\mathds{1},U_i^{\oplus t_i})=0,\quad (\wedge^2U_i)^{G_i}\subseteq(U_i\otimes U_i)^{G_i}=\Hom_{G_i}(U_i^\vee,U_i)=0,
		\end{equation}
		and similarly
		\begin{equation} \label{wedge^2 U_i^vee}
			\Big((U_i^\vee)^{\oplus t_i}\Big)^{G_i}=0,\quad (\wedge^2U_i^\vee)^{G_i}=0.
		\end{equation}
		We then deduce from \eqref{wedge^2 V_i}, \eqref{wedge^2 U_i} and \eqref{wedge^2 U_i^vee} that
		\[\dim(\wedge^2V)^{G_i}=\dim\wedge^2\mathds{1}^{\oplus t_i}+\dim(U_i\otimes U_i^\vee)^{G_i}\leq\binom{t_i}{2}+\dim U_i\otimes U_i^\vee=\binom{t_i}{2}+(\frac{N-t_i}{2})^2.\]
		Therefore we have
		\begin{equation} \label{codim inequality}
			\mathrm{codim}(\wedge^2V)^{G_i}\geq\binom{N}{2}-\binom{t_i}{2}-(\frac{N-t_i}{2})^2=\frac{N+3t_i-2}{4}(N-t_i)=\frac{N+3t_i-2}{4}\mathrm{codim}V^{G_i}.
		\end{equation}
		
		Let $s$ be the largest integer such that $G_s$ is nontrivial.
		
		When $N=2r+1$, we deduce from \eqref{decomposition of V_i} that $t_i\geq1$ and
		\[\frac{N+3t_i-2}{4}\geq\frac{r+1}{2}.\]
		Then \eqref{codim inequality} gives
		\begin{equation} \label{Swan inequality}
			\mathrm{Swan}(\wedge^2V)=\sum_{i=1}^{s}\frac{|G_i|}{|G_0|}\mathrm{codim}(\wedge^2V)^{G_i}\geq\sum_{i=1}^{s}\frac{|G_i|}{|G_0|}\frac{r+1}{2}\mathrm{codim}V^{G_i}=\frac{r+1}{2}\mathrm{Swan}(V).
		\end{equation}
		Combining \eqref{simple wild condition of SO_N} with \eqref{Swan inequality}, we have
		\[\mathrm{Swan}(V)\leq\frac{2r}{r+1}<2,\]
		which forces that $\mathrm{Swan}(V)=0,1$ since $\mathrm{Swan}(V)\in\mathbb{N}$. The case where $\mathrm{Swan}(V)=0$ is excluded, otherwise $V$ is tame and so is $\wedge^2V$, leading to $\mathrm{Swan}(\wedge^2V)=0$. We then conclude that $\mathrm{Swan}(V)=1$.
		
		When $N=2r+2$, we deduce from \eqref{decomposition of V_i} that $t_i$ is even. If $t_1\geq2$, we have $t_i\geq2$ for all $i$ since the sequence $\{t_i\}$ is increasing by definition, hence 
		\[\frac{N+3t_i-2}{4}\geq\frac{r+3}{2}.\]
		Similarly we have
		\[\mathrm{Swan}(V)\leq\frac{2r+2}{r+3}<2,\]
		which forces that $\mathrm{Swan}(V)=1$. If $t_1=0$, we can only deduce that
		\[\frac{N+3t_i-2}{4}\geq\frac{r}{2},\quad\mathrm{Swan}(V)\leq\frac{2r+2}{r}<3,\]
		which forces that $\mathrm{Swan}(V)=1,2$. 
		
		Now it remains to exclude the case where $N=2r+2$, $t_1=0$ and $\mathrm{Swan}(V)=2$.
		
		Since $t_1=0$, the Swan conductor of each irreducible constituent of $V$ must be a positive integer. Then we deduce from $\mathrm{Swan}(V)=2$ that $V$ is either irreducible or a direct sum of two irreducible submodules. If $V$ is irreducible, then $\det V=\varepsilon$ by Proposition \ref{det epsilon} (3), a contradiction with the fact that $\det V=\mathds{1}$. We then obtain the following decomposition where $V_1,V_2$ are irreducible submodules.
		\[V\simeq V_1\oplus V_2,\quad\mathrm{Swan}(V_1)=\mathrm{Swan}(V_2)=1.\]
		Therefore we have
		\begin{equation} \label{decomposition of wedge^2 V}
			\wedge^2V\simeq\wedge^2V_1\oplus\wedge^2V_2\oplus V_1\otimes V_2.
		\end{equation}
		
		We know from Lemma \ref{multi free} that $V_1,V_2$ are both orthogonal, hence we can apply \eqref{End and wedge of swan} and \eqref{decomposition of wedge^2 V} to obtain
		\begin{equation} \label{contradiction 1}
			\mathrm{Swan}(\wedge^2V)=\frac{\mathrm{Swan}(\End V_1)-1}{2}+\frac{\mathrm{Swan}(\End V_2)-1}{2}+\mathrm{Swan}(V_1\otimes V_2)
		\end{equation}
		
		Let $d_j=\dim V_j$ for $j=1,2$, then $V_j$ is pure of break $\frac{1}{d_j}$. If $d_1\neq d_2$, then $V_1\otimes V_2$ is pure of break $\max\{\frac{1}{d_1},\frac{1}{d_2}\}$ by \cite[Lemma 1.3]{Ka88}, and we deduce from \eqref{decomposition of wedge^2 V} that
		\[r+1=\mathrm{Swan}(\wedge^2V)\geq\mathrm{Swan}(V_1\otimes V_2)=d_1d_2\max\{\frac{1}{d_1},\frac{1}{d_2}\}=\max\{d_1,d_2\}>\frac{d_1+d_2}{2}=r+1,\]
		a contradiction. Hence we conclude that $\dim V_1=\dim V_2=r+1$. We can then apply \eqref{tensor of swan} to \eqref{contradiction 1} and obtain that
		\begin{equation} \label{contradiction 2}
			\mathrm{Swan}(\wedge^2V)\geq\mathrm{Swan}(\End V_1)+\mathrm{Swan}(\End V_2)-1.
		\end{equation}
		
		For $j=1,2$, we have $V_j^{G_1}=0$ since $t_1=0$. Applying Proposition \ref{det epsilon} (1) and (2) to $V_j$, we find that $\dim V_j=r+1$ is even, and each irreducible constituent of $V_j|_{G_1}$ has multiplicity one. By Schur's lemma we have
		\[\dim(\End V_j)^{G_1}=a_j\leq\dim V_j=r+1<\frac{(r+1)^2}{2},\]
		where $a_j$ is the number of irreducible constituents of $V_j|_{G_1}$. Hence we have
		\begin{equation} \label{codim of V_j 1}
			\mathrm{codim}(\End V_j)^{G_1}=(r+1)^2-\dim(\End V_j)^{G_1}>\frac{(r+1)^2}{2}=\frac{r+1}{2}\mathrm{codim}V_j^{G_1}.
		\end{equation}
		
		When $2\leq i\leq s$, we have either $V_j^{G_i}=0$ or $V_j^{G_i}=V_j$ by irreducibility of $V_j$. If $V_j^{G_i}=0$, we can apply Lemma \ref{non self-dual} again to find a $G_i$-module $T_{ij}$ such that
		\[V_j|_{G_i}\simeq T_{ij}\oplus T_{ij}^\vee,\]
		and $T_{ij},T_{ij}^\vee$ have no irreducible constituents in common. We compute by Schur's lemma that
		\[\dim\End_{G_i}V_j=\dim\End_{G_i}T_{ij}+\dim\End_{G_i}T_{ij}^\vee\leq\dim\End T_{ij}+\dim\End T_{ij}^\vee=\frac{(r+1)^2}{2}.\]
		Therefore we have
		\begin{equation} \label{codim of V_j 2}
			\mathrm{codim}(\End V_j)^{G_i}\geq(r+1)^2-\frac{(r+1)^2}{2}=\frac{r+1}{2}\mathrm{codim}V_j^{G_i}.
		\end{equation}
		If $V_j^{G_i}=V_j$, \eqref{codim of V_j 2} still holds since both sides equal to zero.
		
		Note that the inequality in \eqref{codim of V_j 1} is strict, we then deduce from \eqref{codim of V_j 1} and \eqref{codim of V_j 2} that
		\begin{equation} \label{Swan of End V_j 1}
			\mathrm{Swan}(\End V_j)>\frac{r+1}{2}\mathrm{Swan}(V_j)=\frac{r+1}{2}.
		\end{equation}
		
		Since $r+1$ is even and $\mathrm{Swan}(\End V_j)$ is an integer, \eqref{Swan of End V_j 1} exactly means that
		\begin{equation} \label{Swan of End V_j 2}
			\mathrm{Swan}(\End V_j)\geq\frac{r+1}{2}+1,\quad j=1,2.
		\end{equation}
		Applying \eqref{Swan of End V_j 2} to \eqref{contradiction 2}, we have
		\[r+1=\mathrm{Swan}(\wedge^2V)\geq2(\frac{r+1}{2}+1)-1=r+2,\]
		a contradiction.
		
		Now we have excluded the case where $\mathrm{Swan}(V)=2$ and finished the proof.
	\end{proof}
	
	\begin{proof} [Proof of Theorem \ref{classification}]
		Let $V=\mathrm{Std}\circ\phi$. 
		
		\textit{Necessity}.
		
		Since $\mathrm{Swan}(V)=1$ by Proposition \ref{Swan=1}, the break decomposition of $V$ gives
		\[V\simeq\tau\oplus\sigma,\quad\mathrm{Swan}(\tau)=1,\quad\mathrm{Swan}(\sigma)=0,\]
		where $\tau$ is irreducible and pure of break $(\dim\tau)^{-1}$. Lemma \ref{multi free} shows that $\tau$ is orthogonal. Now we have $\tau^{P}=0$ by irreducibility, hence we can apply Proposition \ref{det epsilon} (2) and (3) to obtain that
		\begin{equation} \label{det and dim of tau}
			\det\tau=\varepsilon,\quad2\mid\dim\tau.
		\end{equation}
		
		Note that the tame representation $\sigma$ factors through the procyclic group $I/P$, hence each irreducible constituent $\mu$ of $\sigma$ is one-dimensional. The orthogonal condition then forces that $\mu^2=\mathds{1}$, hence we have either $\mu=\mathds{1}$ or $\mu=\varepsilon$. Applying Lemma \ref{multi free}, we can write
		\begin{equation} \label{decomposition of sigma}
			V\simeq\tau\oplus\mathds{1}^{\oplus a_0}\oplus\varepsilon^{\oplus a_1},\quad a_0,a_1\in\{0,1\}.
		\end{equation}
		
		Combining \eqref{det and dim of tau}, \eqref{decomposition of sigma} with the fact that $\det V=\mathds{1}$, we conclude that $\dim\tau=2r$, and $\sigma=\varepsilon$ (resp. $\sigma=\mathds{1}\oplus\varepsilon$) when $N=2r+1$ (resp. $N=2r+2$). This proves \eqref{standard decomposition} and \eqref{properties of tau}.
		
		\textit{Sufficiency}
		
		Let $\sigma=\varepsilon$ (resp. $\sigma=\mathds{1}\oplus\varepsilon$) when $N=2r+1$ (resp. $N=2r+2$). We have
		\begin{equation} \label{final decomposition}
			\wedge^2V\simeq\wedge^2\tau\oplus\wedge^2\sigma\oplus\tau\otimes\sigma.
		\end{equation}
		
		The orthogonality and irreducibility of $\tau$ force that $(\wedge^2\tau)^{I}=0$. We have $\wedge^2\sigma=0$ (resp. $\wedge^2\sigma\simeq\varepsilon$) when $N=2r+1$ (resp. $N=2r+2$), and in both cases $(\wedge^2\sigma)^{I}=0$. Finally, we have $(\tau\otimes\sigma)^{I}=0$ using self-duality of $\tau$ and Schur's lemma. We then conclude by \eqref{final decomposition} that $(\wedge^2V)^{I}=0$.
		
		Choose a tame character $\omega:I\rightarrow\bar{\mathbb{Q}}_\ell^\times$ satisfying $\omega^{2r}=\varepsilon$. Since $\tau$ is pure of break $\frac{1}{2r}$ and
		\[\det(\tau\otimes\omega)=\varepsilon\omega^{2r}=\mathds{1},\]
		we conclude by Theorem \ref{local rigidity} that $\tau\otimes\omega$ is isomorphic to a multiplicative translation of $\rho_{\mathrm{Kl}_{2r},\infty}$. Using \eqref{degree to Swan 1} and \eqref{k=2}, we have
		\[\mathrm{Swan}(\wedge^2\tau)=\mathrm{Swan}(\wedge^2\rho_{\mathrm{Kl}_{2r},\infty})=r-1.\]
		Note that we do not require $p\mid 2r$ here as explained in Remark \ref{distinction with coprime case}.
		
		We then compute by \eqref{final decomposition} that
		\[\mathrm{Swan}(\wedge^2V)=\mathrm{Swan}(\wedge^2\tau)+\mathrm{Swan}(\tau\otimes\sigma)=\begin{cases}
			r-1+1=r=\Big\lfloor\frac{N}{2}\Big\rfloor, & N=2r+1 \\
			r-1+2=r+1=\Big\lfloor\frac{N}{2}\Big\rfloor, & N=2r+2
		\end{cases}\]
		
		We have checked all the conditions in \eqref{simple wild condition of SO_N}, hence $\phi$ is a simple wild parameter by definition.
	\end{proof}
	
	\subsection{Swan conductors of spin representations}
	\begin{nota}
		Recall that the spin group $\mathrm{Spin}_N$ is a double cover of $\mathrm{SO}_N$. To be precise, we have the following exact sequence
		\begin{equation} \label{double cover}
			1\longrightarrow\{\pm1\}\longrightarrow\mathrm{Spin}_N\overset{\Gamma}{\longrightarrow}\mathrm{SO}_N\longrightarrow1
		\end{equation}
		which induces
		\begin{equation} \label{Ad induced by double cover}
			\mathfrak{spin}_N\simeq\mathfrak{so}_N,\quad\mathrm{Ad}_{\mathrm{Spin}_N}\simeq\mathrm{Ad}_{\mathrm{SO}_N}\circ\Gamma.
		\end{equation}
		When $N=2r+1$, $\mathrm{Spin}_N$ admits a $2^r$-dimensional irreducible representation called the spin representation, and we denote it by $\sigma_r$. When $N=2r+2$, $\mathrm{Spin}_N$ admits two $2^r$-dimensional irreducible representations called the half-spin representations, and we denote them by $\sigma_r^+$ and $\sigma_r^-$.
	\end{nota}
	
	\begin{nota}
		From now on, let $V$ be an $N$-dimensional $\bar{\mathbb{Q}}_\ell$-vector space equipped with a nondegenerate symmetric bilinear form. We then identify $\mathrm{SO}_N,\mathrm{Spin}_N$ with $\mathrm{SO}(V),\mathrm{Spin}(V)$ respectively.
	\end{nota}
	
	\begin{prop} \label{(p,r)=1}
		Assume that $p\nmid r$. Let $\phi:I\rightarrow\mathrm{Spin}(V)$ be a simple wild parameter and $P$ be the wild inertia subgroup of $I$.
		
		(1) The wild image $\phi(P)$ is contained in a maximal torus, and $\phi(I)$ admits a unique positive upper ramification break $\frac{1}{2r}$.
		
		(2) Let $\zeta_{2r}\in\bar{\mathbb{F}}_p$ be a primitive $2r^\mathrm{th}$ root of unity. Define
		\[f(p,r)=\#\Big\{(\epsilon_0,\cdots,\epsilon_{r-1})\in\{\pm1\}^r~\Big|~\sum_{i=0}^{r-1}\epsilon_i\zeta_{2r}^i=0\Big\}.\]
		Then we have
		\begin{equation} \label{(p,r)=1 formula}
			\frac{2^r-f(p,r)}{2r}=\begin{cases}
				\mathrm{Swan}(\sigma_r\circ\phi), & N=2r+1 \\
				\mathrm{Swan}(\sigma_r^+\circ\phi)=\mathrm{Swan}(\sigma_r^-\circ\phi), & N=2r+2
			\end{cases}
		\end{equation}
	\end{prop}
	\begin{proof}
		We first prove (1).
		
		Note that $\Gamma\circ\phi$ is a simple wild parameter of $\mathrm{SO}(V)$ by \eqref{Ad induced by double cover}. Then by Theorem \ref{classification}, up to multiplicative translation we have
		\begin{equation} \label{application of classification}
			(\Gamma\circ\phi)|_P\simeq\rho_{\mathrm{Kl}_{2r},\infty}|_P\oplus\mathds{1}^{\oplus N-2r}.
		\end{equation}
		Let $q$ be a power of $p$ such that $\zeta_{2r}\in\mathbb{F}_q$. Applying \cite[Lemma 1.2 and 1.4]{F-W05}, we obtain that
		\begin{equation} \label{A-S sheaf}
			\rho_{\mathrm{Kl}_{2r},\infty}|_P\simeq\bigoplus_{i=0}^{2r-1}\rho_{\mathcal{L}_i,\infty}|_P,
		\end{equation}
		where $\mathcal{L}_i$ is the Artin-Schreier sheaf associated to a nontrivial additive character $\alpha_i:\mathbb{F}_q\rightarrow\bar{\mathbb{Q}}_\ell^\times$, and the relationships between $\alpha_0,\cdots,\alpha_{2r-1}$ are given by
		\[\alpha_i(x)=\alpha_0(\zeta_{2r}^ix),\quad\forall~x\in\mathbb{F}_q,\quad0\leq i\leq2r-1.\]
		
		Set $\beta_i=\rho_{\mathcal{L}_i,\infty}|_P$, then $\beta_{i+r}=\beta_i^{-1}$ for $0\leq i\leq r-1$ since $\zeta^r_{2r}=-1$. Combining \eqref{application of classification} and \eqref{A-S sheaf} together, we have
		\begin{equation} \label{maximal torus}
			(\Gamma\circ\phi)|_P\simeq\mathds{1}^{\oplus N-2r}\oplus\bigoplus_{i=0}^{r-1}(\beta_i\oplus\beta_i^{-1}).
		\end{equation}
		After appropriate choice of a basis, we conclude by \eqref{maximal torus} that $\Gamma\circ\phi(P)$ is contained in a maximal torus $T'\subseteq\mathrm{SO}(V)$, hence $\phi(P)$ is contained in the maximal torus $T=\Gamma^{-1}(T')\subseteq\mathrm{Spin}(V)$.
		
		Once $\phi(P)$ lies in $T$, the arguments in the proof of \cite[Proposition 5.6 (4)]{G-R10} immediately show that $\phi(I)$ admits a unique positive upper ramification break $\frac{1}{2r}$.
		
		Next, we show (2).
		
		Let $\sigma$ denote $\sigma_r$ (resp. $\sigma_r^\pm$) when $N=2r+1$ (resp. $N=2r+2$). We deduce from \eqref{maximal torus} and the weight decomposition of $\sigma|_T$ in \cite[Proposition 6.2.3 and 6.2.4]{G-W09} that $(\sigma\circ\phi)|_P$ has a decomposition
		\begin{equation} \label{weight decomposition}
			(\sigma\circ\phi)|_P\simeq\bigoplus_{\epsilon_0,\cdots,\epsilon_{r-1}\in\{\pm1\}}\Big(\prod_{i=0}^{r-1}\beta_i^{\epsilon_i}\Big)^\frac{1}{2}.
		\end{equation}
		
		We then compute by definition that
		\begin{equation} \label{Swan of spin coprime}
			\mathrm{Swan}(\sigma\circ\phi)=\frac{\dim(\sigma\circ\phi)-\dim(\sigma\circ\phi)^P}{2r}=\frac{2^r-\dim(\sigma\circ\phi)^P}{2r}.
		\end{equation}
		Since $\prod_{i=0}^{r-1}\beta_i^{\epsilon_i}$ is isomorphic to the local monodromy representation at $\infty$ of the Artin-Schreier sheaf associated to the additive character
		\[x\mapsto\alpha_0\Big(\Big(\sum_{i=0}^{r-1}\epsilon_i\zeta_{2r}^i\Big)x\Big),\quad x\in\mathbb{F}_q,\]
		we find from \eqref{weight decomposition} that
		\begin{equation} \label{P-invariant dim}
			\dim(\sigma\circ\phi)^P=f(p,r).
		\end{equation}
		Applying \eqref{P-invariant dim} to \eqref{Swan of spin coprime}, we obtain \eqref{(p,r)=1 formula}.
	\end{proof}
	
	\begin{theorem} \label{application theorem}
		Assume that $r=Dq$ where $q>1$ is a power of $p$ and $p\nmid D$. Let $\phi:I\rightarrow\mathrm{Spin}(V)$ be a simple wild parameter. Taking $d=2D$ in Notation \ref{arithmetic information}, we obtain $S'_\mathbf{t}$ in \eqref{S'_r} for any vector $\mathbf{t}\in\mathbb{N}^{\oplus2D}$. Then we have
		\begin{equation} \label{Swan of spin}
			\frac{1}{2D}\sum_{\mathbf{t}}S'_\mathbf{t}=\begin{cases}
				\mathrm{Swan}(\sigma_r\circ\phi), & N=2r+1 \\
				\mathrm{Swan}(\sigma_r^+\circ\phi)=\mathrm{Swan}(\sigma_r^-\circ\phi), & N=2r+2
			\end{cases}
		\end{equation}
		where the summation on the left hand side of \eqref{Swan of spin} is taken over all vectors
		\[\mathbf{t}=(t_0,\cdots,t_{D-1},0,\cdots,0)\in\mathbb{N}^{\oplus2D},\quad0\leq t_0,\cdots,t_{D-1}\leq q.\]
		In particular, \eqref{Swan of spin} can be simplified as follows when $D=1$.
		\begin{equation} \label{D=1}
			\frac{q2^q-(q-1)2^{q/p}-\sum_{p\mid j}\binom{q}{j}}{2q^2}=\begin{cases}
				\mathrm{Swan}(\sigma_q\circ\phi), & N=2q+1 \\
				\mathrm{Swan}(\sigma_q^+\circ\phi)=\mathrm{Swan}(\sigma_q^-\circ\phi), & N=2q+2
			\end{cases}
		\end{equation}
	\end{theorem}
	
	\begin{rem}
		When $p$ divides the Coxeter number $2r$ of $\mathrm{Spin}(V)$, the wild image $\phi(P)$ is not contained in a maximal torus in general, so the method in Proposition \ref{(p,r)=1} to compute Swan conductors fails. The key point to the proof of Theorem \ref{application theorem} is that the pullback of $\Gamma\circ\phi$ along the Kummer cover $[2D]$ factors through $\mathrm{SL}(U)$ for an $r$-dimensional representation $U$. We can then use $\bigoplus_{j=0}^{r}\wedge^jU$ as a model of the spin representation, and Katz's Local Rigidity Theorem reduces the computation to the case already known in Proposition \ref{Swan of chi_r and chi'_r}.
	\end{rem}
	
	\begin{prop} \label{lift to spin}
		Decompose $V$ into
		\[V\simeq U\oplus U^\vee\oplus L,\quad\dim L=\begin{cases}
			1, & N=2r+1 \\
			2, & N=2r+2
		\end{cases},\]
		where $U\oplus U^\vee$ is hyperbolic quadratic and orthogonal to $L$. Then the natural injection
		\[i:\mathrm{SL}(U)\rightarrow\mathrm{SO}(V),\quad g\mapsto\mathrm{diag}(g,(g^{-1})^\vee,\mathrm{Id}_L)\]
		admits a lifting $\widetilde{i}:\mathrm{SL}(U)\rightarrow\mathrm{Spin}(V)$ such that $i=\Gamma\circ\widetilde{i}$, where $\Gamma$ is defined in \eqref{double cover}. Moreover, we have the following isomorphism of representations of $\mathrm{SL}(U)$.
		\[\bigoplus_{j=0}^{r}\wedge^jU\simeq\begin{cases}
			\sigma_r\circ\widetilde{i}, & N=2r+1 \\
			\sigma_r^+\circ\widetilde{i}\simeq\sigma_r^-\circ\widetilde{i}, & N=2r+2
		\end{cases}\]
	\end{prop}
	\begin{proof}
		See \cite[Chapter IV Proposition 2.1.1 and Chapter IV \S 6.6]{Kn91}.
	\end{proof}
	
	Recall that the Kummer cover $[2D]$ in \eqref{Kummer cover} induces an exact sequence
	\[1\rightarrow I_y\rightarrow I_x\rightarrow\mathbb{Z}/2D\mathbb{Z}\rightarrow1.\]
	
	\begin{prop} \label{spin to sl}
		Assume that $r=Dq$ where $q>1$ is a power of $p$ and $p\nmid D$. Let $\phi:I_x\rightarrow\mathrm{Spin}(V)$ be a simple wild parameter and $P$ be the wild inertia subgroup of $I_x$. Choose $g\in I_x$ whose image in $I_x/P$ is a topological generator.
		
		(1) There exists a $q$-dimensional irreducible representation $W$ of $I_y$ pure of break $\frac{1}{q}$, such that
		\begin{equation} \label{decomposition on I_y}
			V|_{I_y}\simeq U\oplus U^\vee\oplus\mathds{1}^{\oplus N-2r},\quad U=\bigoplus_{j=0}^{D-1}g^jW,
		\end{equation}
		where $U\oplus U^\vee$ is hyperbolic quadratic and orthogonal to $\mathds{1}^{\oplus N-2r}$.
		
		(2) We have $\det W=\det U=\mathds{1}$ as representations of $I_y$, and there exists a homomorphism $\rho_U:I_y\rightarrow\mathrm{SL}(U)$ making the following diagram commutative. Moreover, let $\nu=\widetilde{i}\circ\rho_U$, then we have the following isomorphism of representations of $I_y$.
		\begin{equation} \label{realization of spin}
			\bigoplus_{j=0}^{r}\wedge^jU\simeq\begin{cases}
				\sigma_r\circ\nu, & N=2r+1 \\
				\sigma_r^+\circ\nu\simeq\sigma_r^-\circ\nu, & N=2r+2 
			\end{cases}
		\end{equation}
		\[\begin{tikzcd}[column sep=large, row sep=large]
			I_y
			\arrow[r, "\rho_U"]
			\arrow[rr, bend left=35, "{(\Gamma\circ\phi)|_{I_y}}"]
			\arrow[dr, "\nu"']
			& \mathrm{SL}(U)
			\arrow[r, "i"]
			\arrow[d, "\widetilde{i}"]
			& \mathrm{SO}(V) \\
			& \mathrm{Spin}(V)
			\arrow[ur, "\Gamma"']
			&
		\end{tikzcd}\]
	\end{prop}
	
	\begin{proof}
		We first prove (1).
		
		We know from \eqref{Ad induced by double cover} that $\Gamma\circ\phi$ is a simple wild parameter of $\mathrm{SO}(V)$. Then by Theorem \ref{classification}, there exists an irreducible orthogonal representation $\tau$ of $I_x$ such that
		\begin{equation} \label{decomposition on I_x}
			\mathrm{Swan}_x(\tau)=1,
			\quad V\simeq\begin{cases}
				\tau\oplus\varepsilon, & N=2r+1 \\
				\tau\oplus\varepsilon\oplus\mathds{1}, & N=2r+2
			\end{cases}
		\end{equation}
		Applying Proposition \ref{det epsilon} to $\tau$, there exist a positive integer $m$ and an irreducible representation $W$ of $P$ such that
		\begin{equation} \label{decomposition on P}
			\tau|_{P}\simeq(\bigoplus_{j=0}^{2m-1}g^jW),\quad g^{2m}W=W,
		\end{equation}
		where $W,\cdots,g^{2m-1}W$ are pairwise nonisomorphic.
		
		Note that $\dim W$ is a power of $p$ since $\Gamma\circ\phi(P)$ is a $p$-group, and $p\nmid m$ since $2m$ divides $|\Gamma\circ\phi(I_x)/\Gamma\circ\phi(P)|$ which is coprime to $p$. We then deduce from
		\[2Dq=\dim\tau=2m\cdot\dim W\]
		that $m=D$ and $\dim W=q$. Since $g^{2D}W=W$ and $I_y$ is generated by $g^{2D}$ and $P$, we find that $W,\cdots,g^{2D-1}W$ are actually pairwise nonisomorphic irreducible representations of $I_y$.
		
		Since $g^jW$ is conjugate to $W$, we find that $W,\cdots,g^{2D-1}W$ have the same Swan conductor. We then deduce from
		\[2D=2D\cdot\mathrm{Swan}_x(\tau)=\mathrm{Swan}_y(\tau)=\sum_{j=0}^{2D-1}\mathrm{Swan}_y(g^jW)=2D\cdot\mathrm{Swan}(W)\]
		that $\mathrm{Swan}(W)=1$, hence $W$ is pure of break $\frac{1}{q}$.
		
		Now let $<~,~>$ be the $I_x$-invariant symmetric bilinear form on $V\times V$. We have shown in \eqref{bilinear} that the restriction of $<~,~>$ to $W\times g^jW$ is nondegenerate if $j=D$ and is zero if $j\neq D$. The $I_x$-invariant property of $<~,~>$ then allows us to identify $W^\vee$ with $g^DW$ as representations of $I_y$. We then deduce from \eqref{decomposition on P} that
		\[\tau|_{I_y}\simeq U\oplus U^\vee.\]
		Since $\varepsilon|_{I_y}$ is trivial, we know from \eqref{decomposition on I_x} that the decomposition in \eqref{decomposition on I_y} holds.
		
		Moreover, $U$ is maximal isotropic in $\tau|_{I_y}$, hence $U\oplus U^\vee$ is hyperbolic quadratic by definition. The map $g^jw\mapsto<g^jw,~>|_{g^jW\times\mathds{1}}$ defines a homomorphism from $g^jW$ to $\mathds{1}^\vee=\mathds{1}$. This homomorphism is zero by Schur's lemma, hence we conclude that $U\oplus U^\vee$ is orthogonal to $\mathds{1}^{\oplus N-2r}$.
		
		Next, we show (2).
		
		Let $s$ be the break of $\det W$, we then have $s\leq \frac{1}{q}$ since $W$ is pure of break $\frac{1}{q}$. This forces that $s=0$ because $\mathrm{Swan}(\det W)=s\in\mathbb{N}$. Therefore $\det W$ is trivial on $P$. By Proposition \ref{det epsilon} (2), we have $\det W(g^{2D})=1$. We then conclude that $\det W=\mathds{1}$ as representations of $I_y$. Now we have $\det g^jW=\det W=\mathds{1}$ because $g^jW$ is conjugate to $W$. The direct sum $U=\oplus_{j=0}^{D-1}g^jW$ then gives $\det U=\mathds{1}$.
		
		Define $\rho_U$ to be the restriction of $(\Gamma\circ\phi)|_{I_y}$ to $U$, then $\rho_U$ has image in $\mathrm{SL}(U)$. The relation $(\Gamma\circ\phi)|_{I_y}=i\circ\rho_U$ automatically holds by the decomposition in \eqref{decomposition on I_y}. Applying Proposition \ref{lift to spin}, we obtain \eqref{realization of spin} and finish the proof.
	\end{proof}
	
	\begin{proof} [Proof of Theorem \ref{application theorem}]
		Recall that we construct a homomorphism $\nu:I_y\rightarrow\mathrm{Spin}(V)$ in Proposition \ref{spin to sl} (2) such that
		\[\Gamma\circ\nu(h)=(\Gamma\circ\phi)|_{I_y}(h)=\Gamma\circ\phi_y(h),\quad\forall~h\in P,\]
		where $\phi_y$ denotes the restriction of $\phi$ to $I_y$. Therefore $\nu(h)\phi_y(h)^{-1}\in\{\pm1\}$, and we check that
		\[f:P\rightarrow\{\pm1\},\quad h\mapsto\nu(h)\phi_y(h)^{-1}\]
		is a homomorphism. Then $f$ is forced to be trivial since $P$ is a pro $p$-group and $p$ is odd. We conclude that $\nu$ and $\phi_y$ coincide on $P$.
		
		Let $\sigma$ denote $\sigma_r$ (resp. $\sigma_r^\pm$) when $N=2r+1$ (resp. $N=2r+2$), we compute by the discussion above and \eqref{realization of spin} that
		\begin{equation} \label{Swan of 2D cover}
			\mathrm{Swan}_x(\sigma\circ\phi)=\frac{1}{2D}\mathrm{Swan}_y(\sigma\circ\phi_y)=\frac{1}{2D}\mathrm{Swan}_y(\sigma\circ\nu)=\frac{1}{2D}\mathrm{Swan}_y\Big(\bigoplus_{j=0}^{Dq}\wedge^jU\Big).
		\end{equation}
		Since we have the following identity of wedge products
		\[\bigoplus_{j=0}^{Dq}\wedge^jU=\bigoplus_{j=0}^{Dq}\wedge^j\Big(\bigoplus_{k=0}^{D-1}g^kW\Big)=\bigoplus_{j=0}^{Dq}~\bigoplus_{t_0+\cdots+t_{D-1}=j}~\bigotimes_{k=0}^{D-1}\wedge^{t_k}g^kW=\bigoplus_{0\leq t_0,\cdots,t_{D-1}\leq q}~\bigotimes_{k=0}^{D-1}\wedge^{t_k}g^kW,\]
		we deduce from \eqref{Swan of 2D cover} that
		\begin{equation} \label{final 1}
			\mathrm{Swan}_x(\sigma\circ\phi)=\frac{1}{2D}\sum_{0\leq t_0,\cdots,t_{D-1}\leq q}\mathrm{Swan}_y\Big(\bigotimes_{k=0}^{D-1}\wedge^{t_k}g^kW\Big).
		\end{equation}
		
		Recall that the image of $g$ in $I_x/P$ is a topological generator, hence the restriction of $g$ to $\bar{\mathbb{F}}_p((y))$ is a generator of $\mathrm{Gal}\Big(\bar{\mathbb{F}}_p((y))/\bar{\mathbb{F}}_p((x))\Big)$, where $x=y^{2D}$. We can then choose a primitive $2D^\mathrm{th}$ root of unity $\zeta_{2D}\in\bar{\mathbb{F}}_p$ such that $g(y)=\zeta_{2D}y$. Then $g^kW$ is the multiplicative translation of $W$ induced by $y\mapsto\zeta_{2D}^ky$.
		
		Let $\chi$ be the representation of $I_y$ constructed in Theorem \ref{final consturction} and $\chi_k$ be the multiplicative translation of $\chi$ induced by $y\mapsto\zeta_{2D}^ky$ as in Proposition \ref{reduction to y coordinate}. Since $\chi$ is $q$-dimensional, pure of break $\frac{1}{q}$ and has trivial determinant, we deduce by Theorem \ref{local rigidity} that there exists $c\in\bar{\mathbb{F}}_p^\times$, such that $W$ is isomorphic to the multiplicative translation of $\chi$ induced by $y\mapsto cy$.
		
		Moreover, each $g^kW$ is isomorphic to the multiplicative translation of $\chi_k$ induced by $y\mapsto cy$. We then obtain that $\bigotimes_{k=0}^{D-1}\wedge^{t_k}g^kW$ is isomorphic to the multiplicative translation of $\bigotimes_{k=0}^{D-1}\wedge^{t_k}\chi_k$ induced by $y\mapsto cy$.
		
		In the notation of \eqref{chi_r and chi'_r}, we have
		\[\bigotimes_{k=0}^{D-1}\wedge^{t_k}\chi_k=\chi'_\mathbf{t},\quad\mathbf{t}=(t_0,\cdots,t_{D-1},0,\cdots,0)\in\mathbb{N}^{\oplus2D}.\]
		We then deduce from \eqref{final 1} and the discussion above that
		\begin{equation} \label{final 2}
			\mathrm{Swan}_x(\sigma\circ\phi)=\frac{1}{2D}\sum_{0\leq t_0,\cdots,t_{D-1}\leq q}\mathrm{Swan}_y\Big(\bigotimes_{k=0}^{D-1}\wedge^{t_k}\chi_k\Big)=\frac{1}{2D}\sum_{\mathbf{t}}\mathrm{Swan}_y(\chi'_\mathbf{t}),
		\end{equation}
		where the summation is taken over all vectors
		\[\mathbf{t}=(t_0,\cdots,t_{D-1},0,\cdots,0)\in\mathbb{N}^{\oplus2D},\quad0\leq t_0,\cdots,t_{D-1}\leq q.\]
		Applying Proposition \ref{Swan of chi_r and chi'_r} to \eqref{final 2}, we obtain \eqref{Swan of spin}.
		
		When $D=1$, \eqref{final 2} is simplified into
		\[\mathrm{Swan}(\sigma\circ\phi)=\frac{1}{2}\sum_{t=0}^{q}\mathrm{Swan}(\wedge^t\chi).\]
		We can then apply \eqref{wedge^k Kl_q} directly to obtain \eqref{D=1}.
	\end{proof}

\end{document}